\documentclass[11pt]{amsart}
\usepackage[left=2.3cm, top=2.3cm,bottom=2.3cm,right=2.3cm]{geometry}
\usepackage[T1]{fontenc}
\usepackage[utf8]{inputenc}
\usepackage{amsmath,amssymb,amsthm}
\usepackage{mathtools}
\usepackage{enumitem}
\usepackage[hidelinks]{hyperref}
\usepackage{graphicx}
\usepackage{subcaption}
\usepackage{newtxtext,newtxmath}
\usepackage[nopatch=footnote]{microtype}
\usepackage{booktabs,tabularx,array}
\usepackage{xcolor,fancyhdr}

\numberwithin{equation}{section}
\allowdisplaybreaks[2]

\newtheorem{theorem}{Theorem}[section]
\newtheorem{proposition}[theorem]{Proposition}
\newtheorem{lemma}[theorem]{Lemma}
\newtheorem{corollary}[theorem]{Corollary}
\theoremstyle{definition}

\newtheorem{example}[theorem]{Example}
\newtheorem{remark}[theorem]{Remark}
\theoremstyle{remark}

\newcommand{\R}{\mathbb R}

\newcommand{\E}{\mathbb E}
\newcommand{\PP}{\mathbb P}
\newcommand{\eee}{\mathrm e}

\newcommand{\ind}{\mathbf 1}

\newcommand{\eqD}{\stackrel{\mathrm d}{=}}

\DeclareMathOperator{\relint}{relint}
\DeclareMathOperator{\spanop}{lin}

\newcommand{\dint}{{\rm d}}
\newcommand{\Z}{\mathbb Z}
\DeclareMathOperator{\conv}{conv}
\DeclareMathOperator{\Int}{int}

\begin{document}

\title[Non-absorption probabilities for symmetric random walks]
{Asymptotic non-absorption probabilities for convex hulls of symmetric random walks}

\author{Zakhar Kabluchko}
\address{
Zakhar Kabluchko:
Institut f\"ur Mathematische Stochastik,
Universit\"at M\"unster,
Orl\'eans-Ring 10,
48149 M\"unster, Germany}
\email{zakhar.kabluchko@uni-muenster.de}

\date{\today}

\begin{abstract}
Let \(S_n=\xi_1+\cdots+\xi_n\) be a random walk in \(\mathbb{R}^d\),
\(d\ge2\), with i.i.d.\ increments. Suppose that the distribution
of \(\xi_1\) is symmetric about the origin and that its support linearly
spans \(\mathbb{R}^d\). Let \(H_n=\operatorname{conv}(S_1,\ldots,S_n)\)
be the convex hull of the first \(n\) positions of the walk, and
let \(\operatorname{int} H_n\) denote its interior. We prove that,
as \(n\to\infty\),
\[
\begin{aligned}
 \mathbb{P}[0\notin H_n]
 &\sim \frac{\exp(-D/2)}{2^{d-2}(d-1)!\sqrt{\pi}}\,
       \frac{(\log n)^{d-1}}{\sqrt n},\\
 \mathbb{P}[0\notin\operatorname{int} H_n]
 &\sim \frac{\exp(D/2)}{2^{d-2}(d-1)!\sqrt{\pi}}\,
       \frac{(\log n)^{d-1}}{\sqrt n},
\end{aligned}
\]
where \(D=\sum_{k=1}^\infty k^{-1}\mathbb{P}[S_k=0]<\infty\).
No moment or general position assumptions on the distribution
of \(\xi_1\) are required. In particular, we show that
\(\mathbb{P}[0\notin H_n]\sim
\mathbb{P}[0\notin\operatorname{int} H_n]\)
if and only if the distribution of \(\xi_1\) has no atoms.

As a result of independent interest, we derive formulas for the
numbers of open and closed chambers of a finite arrangement of
affine hyperplanes intersected by a given affine subspace,
without any general position assumption on the subspace.
Our approach is based on the Euler characteristic with compact
support and yields, in particular, extensions of Zaslavsky's formulas.
\end{abstract}



\maketitle

\section{Introduction and main theorem}\label{sec:introduction}
\subsection{Introduction}
Let \(\xi_1,\xi_2,\ldots\) be independent and identically distributed
random vectors in \(\R^d\). Consider the random walk starting at \(S_0=0\)
with partial sums
$$
S_n=\xi_1+\cdots+\xi_n, \qquad n\ge1.
$$
What is the probability that there exists an open half-space
whose boundary passes through the origin and which contains
all the points \(S_1,\ldots,S_n\)?
How does this probability change if we replace the open
half-space by a closed one?
In both questions, the half-space is not prescribed in advance
and may depend on the realization of the random walk. Writing
$$
H_n:=\conv(S_1,\ldots,S_n),
$$
for the convex hull of $S_1,\ldots, S_n$, we see from the
separation theorem that the two probabilities are
\begin{equation}\label{eq:non-absorption}
 p_n:=\PP[0\notin H_n],\qquad
 q_n:=\PP[0\notin\Int H_n],
\end{equation}
respectively, where $\Int A$ denotes the interior of the set $A\subseteq \R^d$.
In particular, \(q_n-p_n=\PP[0\in\partial H_n]\).

\medskip
In this paper, we study the asymptotics of \(p_n\) and \(q_n\) as \(n\to\infty\)
for fixed \(d\), assuming only that the distribution of \(\xi_1\) is
symmetric about the origin and that its support linearly spans \(\R^d\).
Before stating our main theorem, we briefly review some known
exact and asymptotic formulas for \(p_n\) and \(q_n\).

\medskip
\noindent
\emph{The one-dimensional case.}
Consider first the case \(d=1\). Our assumptions mean that
\(\xi_1,\xi_2,\ldots\) are i.i.d.\ real-valued random variables
such that \(\xi_1\eqD-\xi_1\) and \(\PP[\xi_1=0]<1\).
Write
\[
 a_n:=\PP[S_1>0,\ldots,S_n>0],\qquad
 b_n:=\PP[S_1\ge0,\ldots,S_n\ge0],
\]
with \(a_0=b_0=1\).
By symmetry, for \(n\ge1\) we have
\(p_n=2a_n\) and \(q_n=2b_n-\PP[\xi_1=0]^n\). The subtraction accounts
for the path \(S_1=\cdots=S_n=0\), which is counted twice in \(2b_n\).
For \(0\le z<1\), the identities of Sparre
Andersen~\cite{SparreAndersen1954} yield
\begin{equation}\label{eq:sparre-andersen}
 \sum_{n=0}^\infty a_nz^n=\frac{\eee^{-D(z)/2}}{\sqrt{1-z}},
 \qquad
 \sum_{n=0}^\infty b_nz^n=\frac{\eee^{D(z)/2}}{\sqrt{1-z}},
 \qquad
 D(z):=\sum_{k=1}^\infty\frac{z^k}{k}\PP[S_k=0].
\end{equation}
Since the distribution of \(\xi_1\) is nondegenerate, the
Kolmogorov--Rogozin inequality (see~\eqref{eq:kr-atoms} of Appendix~\ref{sec:appendix}) gives \(\PP[S_k=0]=O(k^{-1/2})\).
Hence \(D(z)\uparrow D:=\sum_{k\ge1}k^{-1}\PP[S_k=0]<\infty\)
as \(z\uparrow1\). Both \((a_n)_{n\ge0}\) and \((b_n)_{n\ge0}\)
are nonincreasing by definition. Applying the Hardy--Littlewood--Karamata
Tauberian theorem (see~\eqref{eq:hlk-log-powers} of Appendix~\ref{sec:appendix}) with \(m=0\)
to the two series in~\eqref{eq:sparre-andersen}, we obtain
\begin{equation}\label{eq:one-dimensional-asymptotics}
 a_n\sim\frac{\eee^{-D/2}}{\sqrt{\pi n}},\qquad
 b_n\sim\frac{\eee^{D/2}}{\sqrt{\pi n}},\qquad n\to\infty.
\end{equation}
If the distribution of \(\xi_1\) has no atoms, then \(D(z)=0\)
and~\eqref{eq:sparre-andersen} gives the exact Sparre Andersen formulas
$$
a_n=b_n=4^{-n}\binom{2n}{n},\qquad n\ge1.
$$

\medskip
\noindent
\emph{Exact formula under the general position assumption.}
For \(d\ge2\), a natural analogue of the absence of atoms on the real
line is the general position assumption
\begin{equation}\label{eq:general-position}
 \PP[\xi_1\in L]=0
 \qquad\text{for every affine hyperplane }L\subset\R^d.
\end{equation}
Assuming that \(\xi_1\eqD-\xi_1\) and that
\eqref{eq:general-position} holds, Kabluchko, Vysotsky and
Zaporozhets~\cite[Theorem~1.1]{KVZ2017} proved that
\begin{equation}\label{eq:kvz-exact}
 p_n=q_n=u_{n,d}^{\mathrm{GP}},\qquad
 u_{n,d}^{\mathrm{GP}}:=\frac{2}{2^n n!}
 \sum_{j=0}^{\lfloor(d-1)/2\rfloor}B(n,d-1-2j),
\end{equation}
where the numbers \(B(n,k)\) are defined by
\[
 \prod_{j=1}^n(t+2j-1)=\sum_{k=0}^n B(n,k)t^k
\]
and \(B(n,k)=0\) for \(k\notin\{0,\ldots,n\}\).
In particular, the origin lies on the boundary of \(H_n\)
with probability zero, and the common value of \(p_n\) and
\(q_n\) depends only on \(n\) and \(d\).
Alternative proofs of~\eqref{eq:kvz-exact} were given
in~\cite{PRZ2023} and~\cite{KT2026}.
In Subsection~\ref{subsec:general-position}, we shall give
yet another proof based on a new representation of \(p_n\)
and \(q_n\) in terms of permutation cycles.

For fixed \(d\), Kabluchko, Vysotsky and
Zaporozhets~\cite[Theorem~5.1]{KVZ2017} deduced from~\eqref{eq:kvz-exact} the asymptotic equivalence
\begin{equation}\label{eq:kvz-asymptotics}
 u_{n,d}^{\mathrm{GP}}\sim
 \frac{(\log n)^{d-1}}{2^{d-2}(d-1)!\sqrt{\pi n}},
 \qquad n\to\infty.
\end{equation}
Vysotsky and Zaporozhets~\cite{VZ2018} had previously obtained
\eqref{eq:kvz-exact} and~\eqref{eq:kvz-asymptotics} in dimension two.

\medskip
\noindent
\emph{The simple symmetric random walk.}
The assumption~\eqref{eq:general-position} excludes, in particular,
the simple symmetric random walk on \(\Z^d\). The problem of computing
the absorption probability \(1-p_n\) for this walk was posed in~\cite[Problem~7.1]{KVZ2017}.

Consider the simple symmetric random walk on \(\Z^2\), that is,
let \(\xi_1\) be uniformly distributed on the set
\(\{(1,0),(-1,0),(0,1),(0,-1)\}\).
Table~\ref{tab:square-lattice} gives the first few values of
\(4^n(1-p_n)\) and \(4^n(1-q_n)\), obtained by direct enumeration
of the \(4^n\) possible paths. To the best of our knowledge, no simple closed-form expressions
for \(p_n\) and \(q_n\) are available even in this setting.

\begin{table}[htbp]
\centering
\caption{Numbers of paths of length \(n\) for which \(0\in H_n\)
and \(0\in\Int H_n\), respectively, for the simple symmetric
random walk on \(\Z^2\).}
\label{tab:square-lattice}
\small
\begin{tabular}{@{}l*{10}{r}@{}}
\toprule
\(n\)
 & 1 & 2 & 3 & 4 & 5 & 6 & 7 & 8 & 9 & 10 \\
\midrule
\(4^n(1-p_n)\)
 & 0 & 4 & 16 & 84 & 344 & 1560 & 6360 & 27468 & 111552 & 470608 \\
\(4^n(1-q_n)\)
 & 0 & 0 & 0 & 0 & 0 & 64 & 504 & 3248 & 18096 & 90712 \\
\bottomrule
\end{tabular}
\end{table}

\medskip
\noindent
\emph{Bounds without the general position assumption.}
Returning to symmetric random walks in \(\R^d\), Kabluchko,
Vysotsky and Zaporozhets~\cite[Proposition~2.12]{KVZ2017}
showed that, without assuming~\eqref{eq:general-position},
one still has
\begin{equation}\label{eq:kvz-bounds}
 p_n\le u_{n,d}^{\mathrm{GP}}\le q_n.
\end{equation}
To determine how sharp the bounds in~\eqref{eq:kvz-bounds} are,
we ask whether the ratios \(p_n/u_{n,d}^{\mathrm{GP}}\) and
\(q_n/u_{n,d}^{\mathrm{GP}}\) converge as \(n\to\infty\).
It turns out that both limits exist and depend on the increment
distribution only through the probabilities of return to the origin.

\subsection{Main result}
The following theorem, which is our main result, gives the
asymptotics of \(p_n\) and \(q_n\) for full-dimensional symmetric
random walks in \(\R^d\), \(d\ge2\), without any general position
assumption.
\begin{theorem}\label{thm:non-absorption}
Let \(d\ge2\) be fixed and let \(S_n=\xi_1+\cdots+\xi_n\), \(n\ge1\),
be a random walk in \(\R^d\) with i.i.d.\ increments. Suppose that
\(\xi_1\eqD-\xi_1\) and that the support of the distribution of
\(\xi_1\) linearly spans \(\R^d\). Let \(H_n=\conv(S_1,\ldots,S_n)\).  Then, as \(n\to\infty\),
\begin{align}
 \PP[0\notin H_n]
 &\sim \eee^{-D/2}u_{n,d}^{\mathrm{GP}}
 \sim \frac{\eee^{-D/2}}{2^{d-2}(d-1)!\sqrt{\pi}}\,
       \frac{(\log n)^{d-1}}{\sqrt n},
 \label{eq:main-non-absorption}\\
 \PP[0\notin\Int H_n]
 &\sim \eee^{D/2}u_{n,d}^{\mathrm{GP}}
 \sim \frac{\eee^{D/2}}{2^{d-2}(d-1)!\sqrt{\pi}}\,
       \frac{(\log n)^{d-1}}{\sqrt n},
 \label{eq:main-interior-non-absorption}
\end{align}
where \(u_{n,d}^{\mathrm{GP}}\) is defined
in~\eqref{eq:kvz-exact}, and
\begin{equation}\label{eq:return-series}
 D:=\sum_{k=1}^\infty\frac{\PP[S_k=0]}{k}<\infty.
\end{equation}
In particular,
\begin{equation}\label{eq:conditional-boundary}
 \PP[0\in\partial H_n\mid 0\notin\Int H_n]
 =1-\frac{p_n}{q_n}\longrightarrow 1-\eee^{-D},
 \qquad n\to\infty.
\end{equation}
\end{theorem}

Interestingly, Theorem~\ref{thm:non-absorption} requires no
moment assumptions on the increments \(\xi_i\).
The assumption that the support of the distribution of \(\xi_1\)
linearly spans \(\R^d\) is inessential, provided that
\(\PP[\xi_1=0]<1\). Indeed, if the linear
span of the support is a proper subspace \(V\subset\R^d\)
of dimension \(r\ge2\), we can apply the theorem in \(V\),
replacing \(d\) by \(r\) and taking the interior and boundary
of \(H_n\) with respect to \(V\). For \(r=1\), the corresponding
asymptotics follow from~\eqref{eq:one-dimensional-asymptotics}.

\begin{example}[The simple symmetric random walk on \(\Z^d\)
and tree entropy]\label{ex:tree-entropy}
Consider the simple symmetric random walk on \(\Z^d\), \(d\ge2\),
that is, let \(\xi_1\) be uniformly distributed on the set
\(\{\pm\mathbf e_1,\ldots,\pm\mathbf e_d\}\), where
\(\mathbf e_1,\ldots,\mathbf e_d\) are the standard basis vectors
of \(\R^d\). In this case, the leading constants in
Theorem~\ref{thm:non-absorption} admit an interesting interpretation
in terms of the number of spanning trees of large boxes in \(\Z^d\).

Let \(G_m\) be the subgraph of the nearest-neighbour graph of
\(\Z^d\) induced by the vertex set \(\{1,\ldots,m\}^d\), and
denote by \(\tau(G_m)\) the number of spanning trees of \(G_m\).
The \emph{tree entropy} of \(\Z^d\) is defined by
\begin{equation}\label{eq:tree-entropy}
 h_d:=\lim_{m\to\infty}\frac{1}{m^d}\log\tau(G_m).
\end{equation}
It is known that this limit exists and admits the representations
\begin{equation}\label{eq:tree-entropy-representations}
 h_d=\int_{[0,1]^d}
 \log\left(2d-2\sum_{j=1}^d\cos(2\pi x_j)\right)\dint x
 =\log(2d)-\sum_{k=1}^\infty\frac{\PP[S_k=0]}{k},
\end{equation}
see Felker and Lyons~\cite{FelkerLyons2003} and
Lyons~\cite[p.~492]{Lyons2005}.
Writing
\[
 \kappa_d:=\eee^{h_d}
 =\lim_{m\to\infty}\tau(G_m)^{1/m^d}
\]
for the exponential growth rate of the number of spanning trees
per vertex, we obtain from~\eqref{eq:tree-entropy-representations}
that \(D=\log(2d/\kappa_d)\). Consequently,
Theorem~\ref{thm:non-absorption} yields
\begin{equation}\label{eq:tree-entropy-asymptotics}
 p_n\sim\sqrt{\frac{\kappa_d}{2d}}\,u_{n,d}^{\mathrm{GP}},
 \qquad
 q_n\sim\sqrt{\frac{2d}{\kappa_d}}\,u_{n,d}^{\mathrm{GP}},
 \qquad n\to\infty.
\end{equation}
In particular, we obtain the following relation between
non-absorption probabilities and the number of spanning trees:
\begin{equation}\label{eq:tree-entropy-ratio}
 \lim_{n\to\infty}\frac{p_n}{q_n}
 =\frac{1}{2d}\lim_{m\to\infty}\tau(G_m)^{1/m^d}.
\end{equation}
For \(d=2\), the tree entropy admits the classical explicit
evaluation \(h_2=4G/\pi\), where \(G\) is Catalan's constant.
In the next example, we give a direct elementary derivation
of the corresponding non-absorption asymptotics.
\end{example}

\begin{example}[The simple symmetric random walk on \(\Z^2\)]
\label{ex:square-lattice}
Consider the simple symmetric random walk on \(\Z^2\) and
denote by \(G:=\sum_{j=0}^\infty(-1)^j/(2j+1)^2\) Catalan's
constant. Since \(h_2=4G/\pi\), we have
\(\kappa_2=\eee^{4G/\pi}\). Applying
\eqref{eq:tree-entropy-asymptotics} with \(d=2\), we obtain
\begin{equation}\label{eq:square-lattice-asymptotics}
 p_n\sim\frac{\eee^{2G/\pi}}{2}\,\frac{\log n}{\sqrt{\pi n}},
 \qquad
 q_n\sim 2\eee^{-2G/\pi}\,\frac{\log n}{\sqrt{\pi n}},
 \qquad n\to\infty.
\end{equation}

For completeness, we give an elementary derivation of
\eqref{eq:square-lattice-asymptotics} by evaluating the  series~\eqref{eq:return-series} directly.
Write \(S_n=(X_n,Y_n)\). The processes
\((X_n+Y_n)_{n\ge0}\) and \((X_n-Y_n)_{n\ge0}\) are independent
simple symmetric random walks on \(\Z\). Indeed, the vector of
their increments at each step is uniformly distributed on
\(\{-1,1\}^2\). Thus \(\PP[S_{2k}=0]=c_k^2\), where
\(c_k:=4^{-k}\binom{2k}{k}\), and returns at odd times are
impossible. It follows that
\begin{equation}\label{eq:square-lattice-returns}
 D=\sum_{k=1}^\infty\frac{c_k^2}{2k}
 =\log 4-\frac{4G}{\pi},
\end{equation}
where the second equality is a classical identity,
see, for example,
\cite[p.~142, \S\,6.914]{AdamsHippisley1922}.
To verify this identity, observe that, for \(k\ge1\) and
\(0\le x<1\),
\begin{equation}\label{eq:central-binomial-identities}
 c_k=\frac{2}{\pi}\int_0^{\pi/2}\sin^{2k}t\,\dint t,\qquad
 \sum_{m=1}^\infty\frac{c_m}{2m}x^m
 =\log\frac{2}{1+\sqrt{1-x}}.
\end{equation}
The first identity in~\eqref{eq:central-binomial-identities}
follows by integration by parts, and the second by integrating
the binomial series for \(((1-x)^{-1/2}-1)/(2x)\).
Applying~\eqref{eq:central-binomial-identities} to the series
in~\eqref{eq:square-lattice-returns} and interchanging summation
and integration by Tonelli's theorem, we obtain
\begin{align*}
 D=\frac{2}{\pi}\int_0^{\pi/2}
    \sum_{k=1}^\infty\frac{c_k}{2k}\sin^{2k}t\,\dint t
  =\frac{2}{\pi}\int_0^{\pi/2}
    \log\frac{2}{1+\cos t}\,\dint t
   =-\frac{8}{\pi}\int_0^{\pi/4}\log(\cos t)\,\dint t.
\end{align*}
Finally, integrating the uniformly convergent Fourier series
\[
 \log(2\cos t)=\sum_{j=1}^\infty
 \frac{(-1)^{j-1}}{j}\cos(2jt),
 \qquad 0\le t\le\frac{\pi}{4},
\]
term by term gives
\[
 \int_0^{\pi/4}\log(2\cos t)\,\dint t
 =\frac12\sum_{j=1}^\infty
   \frac{(-1)^{j-1}\sin(j\pi/2)}{j^2}
 =\frac{G}{2}.
\]
This proves~\eqref{eq:square-lattice-returns}, and
\eqref{eq:square-lattice-asymptotics} follows from
Theorem~\ref{thm:non-absorption}.
\end{example}

Theorem~\ref{thm:non-absorption} allows us to characterize the increment
distributions for which both bounds in~\eqref{eq:kvz-bounds} are
asymptotically sharp.

\begin{corollary}\label{cor:non-atomic}
Under the assumptions of Theorem~\ref{thm:non-absorption}, the following assertions are equivalent.
\begin{enumerate}[label=\textup{(\roman*)},nosep]
 \item The distribution of \(\xi_1\) is non-atomic.
 \item \(\PP[S_2=0]=0\).
 \item \(D=0\).
 \item \(p_n\sim q_n\sim u_{n,d}^{\mathrm{GP}}\) as \(n\to\infty\).
\end{enumerate}
\end{corollary}

\begin{proof}
The equivalence of \textup{(iii)} and \textup{(iv)} follows
immediately from~\eqref{eq:main-non-absorption}
and~\eqref{eq:main-interior-non-absorption}.

Let \(\mathcal A:=\{x\in\R^d:\PP[\xi_1=x]>0\}\) be the set of atoms
of the distribution of \(\xi_1\). For every \(k\ge1\),
\begin{equation}\label{eq:returns-atoms}
 \PP[S_k=0]=
 \sum_{\substack{x_1,\ldots,x_k\in\mathcal A\\ x_1+\cdots+x_k=0}}
 \prod_{j=1}^k\PP[\xi_1=x_j].
\end{equation}
Indeed, conditioning on all increments except \(\xi_j\) gives
\(\PP[S_k=0,\,\xi_j\notin\mathcal A]=0\) for each \(1\le j\le k\).
If \(\mathcal A=\varnothing\), then~\eqref{eq:returns-atoms} gives
\(\PP[S_k=0]=0\) for all \(k\ge1\), so \(D=0\).
If \(\mathcal A\ne\varnothing\), symmetry and~\eqref{eq:returns-atoms}
give \(\PP[S_2=0]=\sum_{x\in\mathcal A}\PP[\xi_1=x]^2>0\), whence
\(D\ge\frac12\PP[S_2=0]>0\) by~\eqref{eq:return-series}.
\end{proof}

More generally, it follows from~\eqref{eq:returns-atoms} that
the limits
\[
 \lim_{n\to\infty}\frac{p_n}{u_{n,d}^{\mathrm{GP}}}=\eee^{-D/2},
 \qquad
 \lim_{n\to\infty}\frac{q_n}{u_{n,d}^{\mathrm{GP}}}=\eee^{D/2}
\]
depend only on the locations and masses of the atoms of the
increment distribution.

\begin{example}[Increments supported on the coordinate axes]\label{ex:coordinate-axes}
Let \(\mathbf e_1,\ldots,\mathbf e_d\) be the standard basis of \(\R^d\)
and let \(\xi_1\eqD U\mathbf e_J\), where \(U\) and \(J\) are independent
and uniformly distributed on \([-1,1]\) and \(\{1,\ldots,d\}\), respectively.
Each coordinate hyperplane has probability \(1-1/d\) under the distribution
of \(\xi_1\), so~\eqref{eq:general-position} fails.
Already for \(n=2\) we have \(p_2=1-1/(4d)\) and \(q_2=1\).
Indeed, the segment \([S_1,S_2]\) has empty interior and, up to a null
event, contains the origin precisely when the two increments lie on the
same axis, point in opposite directions and satisfy
\(\|\xi_2\|>\|\xi_1\|\). The probability of this event is
\((1/d)\cdot(1/2)\cdot(1/2)\).

Since the distribution of \(\xi_1\) is non-atomic,
Corollary~\ref{cor:non-atomic} gives \(p_n\sim q_n\sim u_{n,d}^{\mathrm{GP}}\).

Suppose now that we independently replace each increment by zero with
probability \(r\in(0,1)\). The only atom of the new distribution is
at the origin and has mass \(r\). By~\eqref{eq:returns-atoms},
\(\PP[S_k=0]=r^k\), so \(D=-\log(1-r)\). Hence
\[
 p_n\sim\sqrt{1-r}\,u_{n,d}^{\mathrm{GP}},\qquad
 q_n\sim\frac{u_{n,d}^{\mathrm{GP}}}{\sqrt{1-r}},\qquad n\to\infty.
\]
The limit in~\eqref{eq:conditional-boundary} is exactly \(r\).
\end{example}

\subsection{Idea of proof}
As we shall see in Section~\ref{sec:proof}, the study of \(p_n\)
and \(q_n\) leads to two counting problems involving a certain
random linear subspace \(L\) of \(\R^n\). How many closed Weyl
chambers of type \(B_n\) intersect \(L\) only at the origin?
How many open Weyl chambers of type \(B_n\) intersect \(L\)?
This idea was already used by Kabluchko, Vysotsky and
Zaporozhets~\cite{KVZ2017} in their derivation
of~\eqref{eq:kvz-exact}. In their setting, the random subspace
was almost surely in general position with respect to the
reflection arrangement of type \(B_n\). In our setting,
this need no longer be the case.

We therefore begin in Section~\ref{sec:euler-arrangements}
by deriving combinatorial formulas for these two counts
for arbitrary linear subspaces and finite central essential
hyperplane arrangements. Our approach is based on the
Euler characteristic with compact support. Since these results
may be of independent interest, we establish them in the more
general setting of affine hyperplane arrangements and affine
subspaces.

In Section~\ref{sec:proof}, we use these combinatorial formulas
to obtain representations of \(p_n\) and \(q_n\) in terms of
sums of increments over the cycles of a uniform random
permutation of \(\{1,\ldots,n\}\), each cycle being retained
independently with probability \(1/2\).
A key role in both representations is played by the dimension
of the linear span of the retained cycle sums.
Giving the number of steps of the walk a geometric distribution
turns the family of retained cycle sums into a Poisson point
process. This allows us to show that, among the possible
failures of general position, only cycle sums equal to zero
affect the leading constants in the asymptotics of \(p_n\)
and \(q_n\), whereas linear dependencies among the nonzero
cycle sums contribute only to lower-order terms.

\section{The Euler characteristic and hyperplane arrangements}
\label{sec:euler-arrangements}

For our application to random walks, we shall be interested
in the following two questions. Given a finite central
hyperplane arrangement and a linear subspace \(L\), how many
closed chambers \(C\) satisfy \(C\cap L=\{0\}\)? How many
open chambers \(\Int C\) satisfy
\((\Int C)\cap L\ne\varnothing\)?

We first recall some basic properties of the Euler
characteristic with compact support and use them to derive
more general counting formulas for affine hyperplane
arrangements. We then specialize these formulas to finite
real reflection groups, obtaining the
identities~\eqref{eq:closed-chamber-count}
and~\eqref{eq:open-chamber-count} needed in the proof of
Proposition~\ref{prop:cycle-ranks}.

\subsection{The Euler characteristic with compact support}
Let \(V\) be a finite-dimensional real vector space.
Our aim is to introduce the \emph{Euler characteristic with
compact support}, a map \(\chi_c\) which assigns an integer
to every finite union of relatively open polyhedra in \(V\).
We begin by defining what we mean by a relatively open
polyhedron.

A \emph{convex polyhedron} in \(V\) is an intersection of
finitely many closed affine half-spaces. The intersection
of the empty family is understood to be \(V\).  If the bounding hyperplanes all pass through the origin, the
intersection is a \emph{polyhedral cone}.
The \emph{relative interior} \(\relint P\) of a convex polyhedron \(P\)
is its interior with respect to its affine hull. Following
Schneider~\cite[Section~2]{Schneider2018}, we call the relative
interior of a convex polyhedron a \emph{relatively open polyhedron},
or \emph{ro-polyhedron} for short.

To define the Euler characteristic of a finite union \(P\)
of ro-polyhedra, we shall decompose \(P\) into finitely many
pairwise disjoint ro-polyhedra and assign to each piece of
dimension \(j\) the contribution \((-1)^j\). A convenient
way to obtain such a decomposition is to subdivide \(V\)
by a suitable finite arrangement of affine hyperplanes. We shall then show that the sum of these contributions
is independent of the choice of the arrangement.

Let \(\mathcal A=\{H_1,\ldots,H_m\}\) be a finite arrangement of distinct affine
hyperplanes in \(V\). For each \(i\), choose a nonconstant affine
function \(\ell_i:V\to\R\) such that \(H_i=\{x\in V:\ell_i(x)=0\}\).
The \emph{relatively open cells}, or \emph{ro-cells} for short,
of \(\mathcal A\) are the equivalence classes of the relation
\[
 x\sim y\quad\Longleftrightarrow\quad
 \operatorname{sgn}\ell_i(x)=\operatorname{sgn}\ell_i(y)
 \quad\text{for all }i=1,\ldots,m,
\]
where \(\operatorname{sgn}0=0\). Denote the family of ro-cells by \(\mathcal C(\mathcal A)\).
Since the ro-cells are the equivalence classes of the above
relation, they are pairwise disjoint and their union is \(V\).  Each ro-cell is given by affine equalities
and strict affine inequalities. Replacing the strict inequalities by
weak ones gives its closure.
The ro-cell is the relative interior of this closure. 

Conversely, every nonempty ro-polyhedron $Q$ is a ro-cell of some
arrangement. To see this, let \(Q=\relint P\), where
$
 P=\{x\in V:\ell_i(x)\ge0,\ i=1,\ldots,m\}
$
is a nonempty convex polyhedron and \(\ell_1,\ldots,\ell_m\)
are nonconstant affine functions on \(V\). Denote by \(A\)
the affine hull of \(P\) and put
$
 I:=\{i\in\{1,\ldots,m\}:\ell_i(x)=0
       \text{ for every }x\in P\}.
$
We claim that
\[
 Q=\{x\in V:\ell_i(x)=0\text{ for }i\in I,\quad
              \ell_i(x)>0\text{ for }i\notin I\}.
\]
Indeed, if \(x\in Q\) and \(\ell_i(x)=0\), then \(\ell_i\)
is nonnegative in a neighbourhood of \(x\) in \(A\).
Since \(\ell_i\) is affine, this is possible only if it
vanishes identically on \(A\), so that \(i\in I\).
Conversely, any point \(x\) satisfying the conditions on the
right-hand side belongs to \(P\). The strict inequalities
remain valid in a sufficiently small neighbourhood of \(x\)
in \(A\), whereas the equalities hold throughout \(A\).
Thus this neighbourhood is contained in \(P\), proving that
\(x\in Q\).
Consequently, \(Q\) is a ro-cell of the arrangement formed
by the hyperplanes \(\{x\in V:\ell_i(x)=0\}\),
\(i=1,\ldots,m\).

\medskip
Let \(\mathcal U(V)\) be the family of all finite unions of ro-polyhedra
in \(V\). In particular, every convex polyhedron belongs to
\(\mathcal U(V)\). Indeed, every nonempty convex polyhedron is the disjoint union of the relative interiors of its
finitely many nonempty faces, including the polyhedron itself. For \(P\in\mathcal U(V)\), choose an arrangement
\(\mathcal A\) such that \(P\) is a disjoint union of ro-cells of \(\mathcal A\).
Such an arrangement can be obtained by taking the union of the
arrangements for the individual ro-polyhedra.  Put
\begin{equation}\label{eq:euler-cell-sum}
 \chi_{\mathcal A,V}(P):=
 \sum_{\substack{\Delta\in\mathcal C(\mathcal A)\\ \Delta\subseteq P}}
 (-1)^{\dim\Delta}.
\end{equation}

The first question is whether the sum in~\eqref{eq:euler-cell-sum}
depends on the choice of the arrangement \(\mathcal A\) used
to decompose \(P\) into ro-cells. The following lemma shows
that the value of \(\chi_{\mathcal A,V}(P)\) depends only on
\(P\) and is independent of both the arrangement \(\mathcal A\)
and the ambient space \(V\). We may therefore denote it
by \(\chi_c(P)\).

The lemma also collects some basic properties of the Euler
characteristic which we shall need in what follows.
For additivity and the values of the Euler characteristic
on ro-polyhedra and polyhedral cones, see
Schneider~\cite[Theorem~2.3, Lemma~2.1 and Eq.~(20)]{Schneider2018}.
For completeness, we give elementary proofs of all assertions.

\begin{lemma}[Properties of the Euler characteristic]\label{lem:euler-characteristic}
\begin{enumerate}[label=\textup{(\roman*)},ref=\textup{(\roman*)},leftmargin=*]
\item\label{it:euler-independence}
For fixed \(P\in\mathcal U(V)\), the sum in~\eqref{eq:euler-cell-sum}
is the same for all arrangements \(\mathcal A\) for which \(P\) is a
union of ro-cells. It is also unchanged if \(V\) is replaced by any
linear subspace containing \(P\). We denote the common value
by \(\chi_c(P)\) and call it the
\emph{Euler characteristic with compact support} of \(P\).

\item\label{it:euler-additivity}
If \(P_1,\ldots,P_s\in\mathcal U(V)\) are pairwise disjoint, then
\(\chi_c(\bigcup_{i=1}^s P_i)=\sum_{i=1}^s\chi_c(P_i)\).
In particular, \(\chi_c(\varnothing)=0\).

\item\label{it:euler-ro}
For every nonempty ro-polyhedron \(Q\), we have
\(\chi_c(Q)=(-1)^{\dim Q}\).

\item\label{it:euler-cone}
For every closed convex polyhedral cone \(C\),
\[
 \chi_c(C)=
 \begin{cases}
  (-1)^{\dim C},&\text{if \(C\) is a linear subspace},\\
  0,&\text{otherwise}.
 \end{cases}
\]
\item\label{it:euler-polyhedron}
For every nonempty convex polyhedron \(P\) containing no affine
line, we have
\[
 \chi_c(P)=
 \begin{cases}
  1,&\text{if \(P\) is bounded},\\
  0,&\text{if \(P\) is unbounded}.
 \end{cases}
\]
\item\label{it:euler-indicators}
For \(P_1,\ldots,P_s\in\mathcal U(V)\) and \(a_1,\ldots,a_s\in\R\),
\[
 \sum_{i=1}^s a_i\ind_{P_i}(x)=0\quad\text{for every }x\in V
 \qquad\Longrightarrow\qquad
 \sum_{i=1}^s a_i\chi_c(P_i)=0.
\]
\end{enumerate}
\end{lemma}

\begin{proof}
To prove~\ref{it:euler-independence}, let \(\mathcal A\) and
\(\mathcal B\) be two arrangements of affine hyperplanes in \(V\)
such that \(P\) is a disjoint union of ro-cells of \(\mathcal A\)
and also a disjoint union of ro-cells of \(\mathcal B\).
Consider the arrangement \(\mathcal A\cup\mathcal B\), which
induces a common refinement of the two subdivisions of \(V\).
Starting from \(\mathcal A\), we can obtain this arrangement
by adding the hyperplanes of \(\mathcal B\setminus\mathcal A\)
one at a time. Similarly, starting from \(\mathcal B\), we can
add the hyperplanes of \(\mathcal A\setminus\mathcal B\)
one at a time. At each step, \(P\) remains a disjoint union
of ro-cells of the resulting arrangement.

It therefore suffices to show that adding a single hyperplane
does not change the sum in~\eqref{eq:euler-cell-sum}.
Indeed, a ro-cell of dimension \(j\) remains unchanged if it
is contained in the additional hyperplane or disjoint from it.
Otherwise, since the ro-cell is relatively open and convex,
it splits into two ro-cells of dimension \(j\) and one ro-cell
of dimension \(j-1\). Its contribution
to~\eqref{eq:euler-cell-sum} is unchanged since
\(2(-1)^j+(-1)^{j-1}=(-1)^j\).
Consequently,
\[
 \chi_{\mathcal A,V}(P)
 =\chi_{\mathcal A\cup\mathcal B,V}(P)
 =\chi_{\mathcal B,V}(P).
\]

Now let \(W\) be any linear subspace of \(V\) containing \(P\).
Restrict the functions \(\ell_i\) to \(W\) and discard the constant
restrictions.
The ro-cells of the resulting arrangement in \(W\) are the nonempty
intersections \(\Delta\cap W\), \(\Delta\in\mathcal C(\mathcal A)\).
Every ro-cell contained in \(P\) is already contained in \(W\), so the
sum in~\eqref{eq:euler-cell-sum} is the same in \(V\) and in \(W\).

\smallskip
For~\ref{it:euler-additivity}, choose a common arrangement for
\(P_1,\ldots,P_s\) and group the ro-cells in the union according to
the set \(P_i\) containing them. Use~\eqref{eq:euler-cell-sum}.

\smallskip
To prove~\ref{it:euler-ro}, recall that every nonempty
ro-polyhedron \(Q\) is a ro-cell of some arrangement
\(\mathcal A\). For such a choice of \(\mathcal A\), the sum
in~\eqref{eq:euler-cell-sum} with \(P=Q\) consists of exactly
one term, namely \((-1)^{\dim Q}\).

\smallskip
To prove~\ref{it:euler-cone}, observe first that the case in
which \(C\) is a linear subspace follows from~\ref{it:euler-ro}.
In the remaining case, the idea of the proof is to partition
\(C\) into finitely many pairs of ro-polyhedra of consecutive
dimensions, so that their contributions to the Euler
characteristic cancel.

To illustrate this idea, consider the positive quadrant
\(C=[0,\infty)^2\) and take \(v=(1,1)\). The boundary of \(C\)
consists of three ro-cells, namely the origin and the two open
coordinate rays. To each of these ro-cells \(\Delta\), we
associate the ro-polyhedron
\[
 \Delta^+:=\{y+tv:y\in\Delta,\ t>0\}.
\]
This gives the following three pairs of ro-polyhedra:
\[
\begin{array}{c@{\qquad\qquad}c}
 \Delta & \Delta^+\\[2pt]
 \hline
 \{(0,0)\} & \{(t,t):t>0\}\\
 \{(t,0):t>0\} & \{(x_1,x_2):x_1>x_2>0\}\\
 \{(0,t):t>0\} & \{(x_1,x_2):x_2>x_1>0\}.
\end{array}
\]
These six ro-polyhedra form a partition of \(C\). Hence,
by~\ref{it:euler-additivity} and~\ref{it:euler-ro},
\[
 \chi_c(C)=(1-1)+(-1+1)+(-1+1)=0.
\]

We now generalize this construction to an arbitrary closed
convex polyhedral cone \(C\) which is not a linear subspace.
Working in \(W=\spanop C\), write
\[
 C=\{x\in W:\ell_i(x)\ge0,\ i=1,\ldots,m\}
\]
with \(m\ge1\) and nonzero linear forms \(\ell_i\) on \(W\).
Choose \(v\in\relint C\). Since \(v\) is an interior point of \(C\)
in \(W\), we have \(\ell_i(v)>0\) for each \(i\). Dividing each form
by its value at \(v\), we may assume that \(\ell_i(v)=1\) for all \(i\).
Since \(y\in C\) lies on the relative boundary of \(C\) precisely
when \(\min_i\ell_i(y)=0\), every \(x\in C\) has a unique
representation \(x=y+tv\) with \(t\ge0\) and \(y\) on this boundary,
given by
\[
 t=\min_{1\le i\le m}\ell_i(x),\qquad y=x-tv.
\]
The hyperplanes \(\ker\ell_i\) subdivide the relative boundary of
\(C\) into ro-cells \(\Delta\). By the uniqueness of the representation,
the sets
$\Delta$ and $\Delta^+:= \{y+tv:y\in\Delta,\ t>0\}$,
as \(\Delta\) ranges over these ro-cells, form a partition of \(C\).
Each \(\Delta\) lies in some \(\ker\ell_i\), so \(v\notin\spanop\Delta\).
Thus \((y,t)\mapsto y+tv\) is a linear isomorphism from
\((\spanop\Delta)\times\R\) onto its image. It takes the ro-polyhedron
\(\Delta\times(0,\infty)\) onto $\Delta^+$.
The two sets therefore have dimensions \(\dim\Delta\) and
\(\dim\Delta+1\), and their contributions cancel
by~\ref{it:euler-additivity} and~\ref{it:euler-ro}.

\smallskip
To prove~\ref{it:euler-polyhedron}, we shall deduce the assertion
from~\ref{it:euler-cone} by constructing a polyhedral cone in
one additional dimension. Write
\[
 P=\{x\in V:\ell_i(x)\ge b_i,\ i=1,\ldots,m\},
\]
where \(\ell_1,\ldots,\ell_m\) are linear forms on \(V\) and
\(b_1,\ldots,b_m\in\R\). Consider the polyhedral cone
\[
 C:=\{(x,t)\in V\times\R:t\ge0,\ \ell_i(x)\ge tb_i,\
 i=1,\ldots,m\}.
\]
The intersection of \(C\) with the hyperplane \(\{t=1\}\)
is precisely \(P\times\{1\}\). Since \(P\ne\varnothing\)
and \(C\subseteq V\times[0,\infty)\), the cone \(C\) is not
a linear subspace. Hence, by~\ref{it:euler-cone},
\(\chi_c(C)=0\).

Decompose \(C\) into the following two disjoint sets:
\begin{align*}
 C_0&:=C\cap\{t=0\}
 =\{(v,0):v\in V,\ \ell_i(v)\ge0,\ i=1,\ldots,m\},\\
 C_+&:=C\cap\{t>0\}
 =\{(tx,t):x\in P,\ t>0\}.
\end{align*}
We claim that
\begin{equation}\label{eq:euler-positive-cone}
 \chi_c(C_+)=-\chi_c(P).
\end{equation}
Indeed, decompose \(P\) into finitely many pairwise disjoint
ro-cells \(\Delta\) of some hyperplane arrangement in \(V\).
To each such ro-cell associate the set
\[
 \widehat\Delta:=\{(tx,t):x\in\Delta,\ t>0\}.
\]
These sets form a partition of \(C_+\). Moreover, each
\(\widehat\Delta\) is a ro-polyhedron. To see this, recall
that \(\Delta\) can be described by affine equalities and
strict affine inequalities. To obtain a description of
\(\widehat\Delta\), replace each equality \(\ell(x)=b\) and
each inequality \(\ell(x)>b\), where \(\ell\) is a linear form,
by \(\ell(x)=tb\) and \(\ell(x)>tb\), respectively, and add
the inequality \(t>0\).

Furthermore, \(\dim\widehat\Delta=\dim\Delta+1\).
Indeed, the affine hull of \(\widehat\Delta\) is the linear
span of \(\Delta\times\{1\}\), since \(\widehat\Delta\)
consists of all positive multiples of the points of
\(\Delta\times\{1\}\).
Consequently, by~\ref{it:euler-additivity}
and~\ref{it:euler-ro},
\[
 \chi_c(C_+)
 =\sum_\Delta(-1)^{\dim\widehat\Delta}
 =\sum_\Delta(-1)^{\dim\Delta+1}
 =-\chi_c(P),
\]
proving~\eqref{eq:euler-positive-cone}. Hence,
\[
 0=\chi_c(C)=\chi_c(C_0)+\chi_c(C_+)
 =\chi_c(C_0)-\chi_c(P).
\]
It remains to determine the Euler characteristic of the
polyhedral cone \(C_0\).

Observe that if \((v,0)\in C_0\), then \(x+sv\in P\)
for every \(x\in P\) and every \(s\ge0\), since
\[
 \ell_i(x+sv)=\ell_i(x)+s\ell_i(v)\ge b_i,
 \qquad i=1,\ldots,m.
\]
In particular, if \(P\) is bounded, then \(C_0=\{0\}\)
and hence \(\chi_c(P)=\chi_c(C_0)=1\).

Suppose now that \(P\) is unbounded. Fix a Euclidean norm
on \(V\) and choose a sequence \(x_n\in P\) such that
\(\|x_n\|\to\infty\). Passing to a subsequence, we may
assume that \(x_n/\|x_n\|\to v\) for some \(v\in V\)
with \(\|v\|=1\). Since
\[
 \ell_i\left(\frac{x_n}{\|x_n\|}\right)
 \ge\frac{b_i}{\|x_n\|},
 \qquad i=1,\ldots,m,
\]
letting \(n\to\infty\) yields \(\ell_i(v)\ge0\) for every
\(i\). Thus \((v,0)\in C_0\). On the other hand,
\((-v,0)\notin C_0\), since otherwise, for any \(x\in P\),
the entire affine line \(\{x+sv:s\in\R\}\) would be
contained in \(P\), contrary to our assumption.
Consequently, \(C_0\) is not a linear subspace.
Applying~\ref{it:euler-cone} once again, we obtain
\(\chi_c(P)=\chi_c(C_0)=0\).

\smallskip
Finally, to prove~\ref{it:euler-indicators}, suppose that
$\sum_{i=1}^s a_i\ind_{P_i}(x)=0$ for every $x\in V$.
Choose an arrangement \(\mathcal A\) such that each of the sets
\(P_1,\ldots,P_s\) is a disjoint union of ro-cells of
\(\mathcal A\). Fix a ro-cell \(\Delta\in\mathcal C(\mathcal A)\)
and choose any point \(x_\Delta\in\Delta\). For every
\(i=1,\ldots,s\), either \(\Delta\subseteq P_i\) or
\(\Delta\cap P_i=\varnothing\). Consequently,
\begin{equation}\label{eq:euler-cell-coefficients}
 0=\sum_{i=1}^s a_i\ind_{P_i}(x_\Delta)
  =\sum_{\substack{1\le i\le s\\ \Delta\subseteq P_i}}a_i.
\end{equation}
Using~\eqref{eq:euler-cell-sum}, interchanging the order of
summation and applying~\eqref{eq:euler-cell-coefficients},
we obtain
\begin{align*}
 \sum_{i=1}^s a_i\chi_c(P_i)
 =\sum_{i=1}^s a_i
   \sum_{\substack{\Delta\in\mathcal C(\mathcal A)\\
                    \Delta\subseteq P_i}}
   (-1)^{\dim\Delta}
 =\sum_{\Delta\in\mathcal C(\mathcal A)}
   (-1)^{\dim\Delta}
   \sum_{\substack{1\le i\le s\\ \Delta\subseteq P_i}}a_i
 =0.
\end{align*}
This completes the proof of~\ref{it:euler-indicators}.
\end{proof}

\begin{remark}\label{rem:euler-recession}
The proof of Lemma~\ref{lem:euler-characteristic} \ref{it:euler-polyhedron} actually establishes the identity
\begin{equation}\label{eq:euler-recession}
 \chi_c(P)=\chi_c(\operatorname{rec}P)
\end{equation}
for every nonempty convex polyhedron \(P\), where
\[
 \operatorname{rec}P
 :=\{v\in V:x+tv\in P
       \text{ for every }x\in P\text{ and every }t\ge0\}
\]
is the \emph{recession cone} of \(P\). Indeed, in the notation
used in the proof, \(C_0=(\operatorname{rec}P)\times\{0\}\),
and the assumption that \(P\) contains no affine line was
used only after establishing the equality
\(\chi_c(P)=\chi_c(C_0)\).
For example, the infinite strip \(P=[0,1]\times\R\)
has recession cone \(\operatorname{rec}P=\{0\}\times\R\).
Hence, by~\eqref{eq:euler-recession} and
Lemma~\ref{lem:euler-characteristic}\ref{it:euler-cone},
we have \(\chi_c(P)=-1\).
\end{remark}

\begin{remark}[Relation to the ordinary Euler characteristic
in algebraic topology]
Let \(T\) be a topological space and denote by \(H^j(T;\mathbb Q)\)
its \(j\)th singular cohomology group with rational coefficients.
Suppose that these groups are finite-dimensional and vanish
in sufficiently high degrees. The \emph{ordinary Euler
characteristic} of \(T\) is defined by
\[
 \chi(T):=\sum_{j\ge0}(-1)^j\dim H^j(T;\mathbb Q).
\]
For every compact \(P\in\mathcal U(V)\), the Euler characteristic
\(\chi_c(P)\) introduced above coincides with \(\chi(P)\).
More generally, for every locally compact \(P\in\mathcal U(V)\),
we have
\[
 \chi_c(P)=\sum_{j\ge0}(-1)^j\dim H_c^j(P;\mathbb Q),
\]
where \(H_c^j(P;\mathbb Q)\) denotes the \(j\)th cohomology
group of \(P\) with compact support and rational coefficients,
see Beke~\cite[Lemma~3.6]{Beke2011}.
For noncompact sets, the two Euler characteristics may differ.
For example, the ordinary Euler characteristic of every
nonempty convex set is \(1\), since such a set is contractible,
whereas
\[
 \chi_c([0,1])=1,\qquad
 \chi_c((0,1))=-1,\qquad
 \chi_c([0,1))=0.
\]
\end{remark}

\subsection{Counting chambers of affine hyperplane arrangements}
\label{subsec:counting-affine-chambers}

Let \(\mathcal A\) be a finite arrangement of distinct affine
hyperplanes in an \(n\)-dimensional real vector space \(V\).
We call the \(n\)-dimensional ro-cells of \(\mathcal A\) its
\emph{open chambers} and their closures its \emph{closed chambers}.
Denote the set of closed chambers by \(\mathcal R(\mathcal A)\).
The open chambers are thus the sets \(\Int C\),
\(C\in\mathcal R(\mathcal A)\). Our aim is to count the closed
and the open chambers intersected by a given affine subspace of
\(V\). We impose no general position assumption on this subspace.

The \emph{flats} of \(\mathcal A\) are the nonempty intersections
of subfamilies of \(\mathcal A\), including \(V\) as the intersection
of the empty family. Ordered by reverse inclusion, the flats form
the \emph{intersection poset} \(\mathcal L(\mathcal A)\).
For \(X\in\mathcal L(\mathcal A)\), write \(\mu(X):=\mu(V,X)\)
for the value of the M\"obius function of this poset on the
interval from \(V\) to \(X\). These numbers are determined by
\begin{equation}\label{eq:arrangement-mobius}
 \mu(V)=1,\qquad
 \sum_{\substack{Y\in\mathcal L(\mathcal A)\\Y\supseteq X}}
 \mu(Y)=0
 \quad\text{for every }X\in\mathcal L(\mathcal A)\setminus\{V\}.
\end{equation}

We begin with the case where the affine subspace consists of a
single point \(x\). The number of open chambers containing \(x\)
is either \(0\) or \(1\), whereas several closed chambers may
contain \(x\).

\begin{lemma}\label{lem:arrangement-indicators}
For every \(x\in V\), we have
\begin{align}
 \sum_{C\in\mathcal R(\mathcal A)}\ind_C(x)
 &=\sum_{X\in\mathcal L(\mathcal A)}|\mu(X)|\,\ind_X(x),
 \label{eq:arrangement-closed-indicators}\\
 \sum_{C\in\mathcal R(\mathcal A)}\ind_{\Int C}(x)
 &=\sum_{X\in\mathcal L(\mathcal A)}\mu(X)\,\ind_X(x).
 \label{eq:arrangement-open-indicators}
\end{align}
Moreover, for every \(X\in\mathcal L(\mathcal A)\),
\begin{equation}\label{eq:arrangement-mobius-sign}
 (-1)^{n-\dim X}\mu(X)>0.
\end{equation}
\end{lemma}

\begin{proof}
We first show by induction on the number of hyperplanes that
there are positive integers \(b_{\mathcal A}(X)\) such that
\eqref{eq:arrangement-closed-indicators}
and~\eqref{eq:arrangement-open-indicators} hold with
\(|\mu(X)|\) and \(\mu(X)\) replaced by \(b_{\mathcal A}(X)\)
and \((-1)^{n-\dim X}b_{\mathcal A}(X)\), respectively.
We shall then identify these coefficients using
\eqref{eq:arrangement-mobius}.

If \(\mathcal A=\varnothing\), the only chamber and the only flat
are both equal to \(V\), so we take \(b_{\mathcal A}(V)=1\).
Otherwise, fix \(H\in\mathcal A\) and consider the arrangements
\[
 \mathcal A':=\mathcal A\setminus\{H\},\qquad
 \mathcal A'':=\{H\cap H':H'\in\mathcal A',\
                              H\cap H'\ne\varnothing\}.
\]
The \emph{deletion} \(\mathcal A'\) is an arrangement in \(V\)
and the \emph{restriction} \(\mathcal A''\) is an arrangement in
the affine space \(H\), with repeated hyperplanes listed only once.
Both have fewer hyperplanes than \(\mathcal A\). Choosing an origin
in \(H\), we may apply the induction hypothesis to \(\mathcal A''\)
in dimension \(n-1\). Its open chambers are taken relative to \(H\).

\smallskip
\noindent
\emph{Effect of adding \(H\) on the chambers.}
Consider a closed chamber \(C\in\mathcal R(\mathcal A')\).
If \(H\cap\Int C=\varnothing\), then \(C\) remains a chamber
of \(\mathcal A\). Otherwise, the two closed half-spaces bounded
by \(H\) cut \(C\) into two closed chambers \(C_+\) and \(C_-\)
of \(\mathcal A\). Put \(D:=C\cap H\). Then
\(\relint D=(\Int C)\cap H\). Indeed, the strict inequalities
describing \(\Int C\), restricted to \(H\), have a common solution
and describe the relative interior of \(D\).

As \(C\) ranges over the chambers cut by \(H\), the sets \(D\)
run through \(\mathcal R(\mathcal A'')\), each exactly once.
To see this, observe that the open chambers of \(\mathcal A''\)
are precisely the nonempty sets \((\Int C)\cap H\). Two points
of \(H\) outside the hyperplanes of \(\mathcal A''\) lie in the
same open chamber of \(\mathcal A''\) if and only if they lie
on the same side of each hyperplane of \(\mathcal A'\). Indeed,
each \(H'\in\mathcal A'\) either cuts \(H\) along a hyperplane
of \(\mathcal A''\) or has all of \(H\) strictly on one side.
Taking closures in \(H\) gives the assertion.

Since \(C_+\cup C_-=C\) and \(C_+\cap C_-=D\), whereas
\(\Int C\) is the disjoint union of \(\Int C_+\), \(\Int C_-\)
and \(\relint D\), we have
\[
 \ind_{C_+}+\ind_{C_-}=\ind_C+\ind_D,\qquad
 \ind_{\Int C_+}+\ind_{\Int C_-}=\ind_{\Int C}-\ind_{\relint D}.
\]
Summing over the chambers cut by \(H\) and including the
unchanged chambers on both sides, we obtain
\begin{align}
 \sum_{C\in\mathcal R(\mathcal A)}\ind_C
 &=\sum_{C\in\mathcal R(\mathcal A')}\ind_C
   +\sum_{D\in\mathcal R(\mathcal A'')}\ind_D,
 \label{eq:deletion-closed-indicators}\\
 \sum_{C\in\mathcal R(\mathcal A)}\ind_{\Int C}
 &=\sum_{C\in\mathcal R(\mathcal A')}\ind_{\Int C}
   -\sum_{D\in\mathcal R(\mathcal A'')}\ind_{\relint D}.
 \label{eq:deletion-open-indicators}
\end{align}
Here we regard the indicators of subsets of \(H\) as functions on
\(V\) by setting them equal to zero outside \(H\).

\smallskip
\noindent
\emph{Effect of adding \(H\) on the coefficients.}
The nonempty intersections formed without \(H\) are precisely
the flats of \(\mathcal A'\). Those formed with \(H\) are
precisely the flats of \(\mathcal A''\), since we can first
intersect each of the other hyperplanes with \(H\). Thus
\[
 \mathcal L(\mathcal A)
 =\mathcal L(\mathcal A')\cup\mathcal L(\mathcal A'').
\]
The two sets on the right may have common elements. Set
\(b_{\mathcal A'}(X)=0\) if \(X\notin\mathcal L(\mathcal A')\),
and use the same convention for \(\mathcal A''\).
Applying the induction hypothesis to the two sums on the
right-hand side of~\eqref{eq:deletion-closed-indicators}, we
find that the coefficient of \(\ind_X\) is
\[
 b_{\mathcal A}(X):=b_{\mathcal A'}(X)+b_{\mathcal A''}(X)>0
 \qquad\text{for every }X\in\mathcal L(\mathcal A).
\]
In~\eqref{eq:deletion-open-indicators} the contribution from
\(\mathcal A''\) is subtracted. Since \(\dim H=n-1\), the
coefficient of \(\ind_X\) is therefore
\[
 (-1)^{n-\dim X}b_{\mathcal A'}(X)
 -(-1)^{n-1-\dim X}b_{\mathcal A''}(X)
 =(-1)^{n-\dim X}b_{\mathcal A}(X).
\]
This completes the induction.

\smallskip
\noindent
\emph{Identification of the coefficients.}
Fix \(X\in\mathcal L(\mathcal A)\) and choose \(x\in X\) lying in
no flat properly contained in \(X\). Such a point exists since
finitely many proper affine subspaces of \(X\) cannot cover \(X\).
A flat \(Y\) contains \(x\) if and only if \(Y\supseteq X\).
Indeed, if \(x\in Y\), then \(X\cap Y\) is a flat containing
\(x\) and contained in \(X\), so \(X\cap Y=X\).
If \(X=V\), the point \(x\) belongs to exactly one open chamber.
If \(X\ne V\), it lies on a hyperplane of \(\mathcal A\) and
belongs to no open chamber. Evaluating the expansion for the
open chambers at \(x\) gives
\[
 \sum_{\substack{Y\in\mathcal L(\mathcal A)\\Y\supseteq X}}
 (-1)^{n-\dim Y}b_{\mathcal A}(Y)
 =\begin{cases}
    1,&X=V,\\
    0,&X\ne V.
  \end{cases}
\]
Comparison with~\eqref{eq:arrangement-mobius} yields
\(\mu(X)=(-1)^{n-\dim X}b_{\mathcal A}(X)\).
Since \(b_{\mathcal A}(X)>0\), this proves all three assertions.
\end{proof}

Let \(M\subseteq V\) be a nonempty affine subspace and put
\[
 \mathcal L_M(\mathcal A)
 :=\{X\in\mathcal L(\mathcal A):X\cap M\ne\varnothing\}.
\]
In a sum over \(\mathcal L_M(\mathcal A)\), distinct flats
\(X\) are counted separately even if their intersections with \(M\)
coincide. For example, if \(\mathcal A\) consists of the two
coordinate axes in \(\R^2\) and \(M\) is the line \(x_1=x_2\),
then the two axes and the origin are three distinct flats whose
intersections with \(M\) all equal \(\{0\}\).

Recall that \(\mathcal A\) is called \emph{essential} if the
linear parts of the affine functions defining its hyperplanes
span the dual space \(V^*\). Equivalently, the only vector \(v\)
such that \(H+v=H\) for every \(H\in\mathcal A\) is \(v=0\).

\begin{proposition}\label{prop:affine-chamber-counts}
Let \(\mathcal A\) be a finite arrangement of affine hyperplanes
in \(V\) and let \(M\subseteq V\) be a nonempty affine subspace.
Then
\begin{align}
 \#\{C\in\mathcal R(\mathcal A):C\cap M\ne\varnothing\}
 &=\sum_{X\in\mathcal L_M(\mathcal A)}|\mu(X)|,
 \label{eq:affine-closed-count}\\
 \#\{C\in\mathcal R(\mathcal A):(\Int C)\cap M\ne\varnothing\}
 &=(-1)^{\dim M}\sum_{X\in\mathcal L_M(\mathcal A)}
       \mu(X)(-1)^{\dim(X\cap M)}.
 \label{eq:affine-open-count}
\end{align}
If, in addition, \(\mathcal A\) is essential, then
\begin{align}
 \#\{C\in\mathcal R(\mathcal A):
     C\cap M\text{ is nonempty and bounded}\}
 &=\sum_{X\in\mathcal L_M(\mathcal A)}
       |\mu(X)|(-1)^{\dim(X\cap M)},
 \label{eq:affine-bounded-count}\\
 \#\{C\in\mathcal R(\mathcal A):C\cap M\text{ is unbounded}\}
 &=2\sum_{\substack{X\in\mathcal L_M(\mathcal A)\\
                    \dim(X\cap M)\text{ odd}}}|\mu(X)|.
 \label{eq:affine-unbounded-count}
\end{align}
\end{proposition}

\begin{proof}
Let \(P\subseteq V\) be a convex polyhedron. Multiplying
\eqref{eq:arrangement-closed-indicators}
and~\eqref{eq:arrangement-open-indicators} by \(\ind_P(x)\)
replaces each indicator \(\ind_Q(x)\) by \(\ind_{Q\cap P}(x)\).
Each \(Q\cap P\) belongs to \(\mathcal U(V)\), since it is a
union of ro-cells of the arrangement obtained by adjoining to
\(\mathcal A\) the bounding hyperplanes of the half-spaces
defining \(P\).
Applying Lemma~\ref{lem:euler-characteristic}\ref{it:euler-indicators}
to the resulting identities, we obtain
\begin{align}
 \sum_{C\in\mathcal R(\mathcal A)}\chi_c(C\cap P)
 &=\sum_{X\in\mathcal L(\mathcal A)}
       |\mu(X)|\,\chi_c(X\cap P),
 \label{eq:arrangement-euler-closed}\\
 \sum_{C\in\mathcal R(\mathcal A)}\chi_c((\Int C)\cap P)
 &=\sum_{X\in\mathcal L(\mathcal A)}
       \mu(X)\,\chi_c(X\cap P).
 \label{eq:arrangement-euler-open}
\end{align}

\smallskip
\noindent
\emph{Proof of~\eqref{eq:affine-closed-count}.}
We want every nonempty intersection \(C\cap M\) to contribute
\(1\), even if it is unbounded. To this end, choose one point
from each nonempty set \(C\cap M\), \(C\in\mathcal R(\mathcal A)\),
and one point from each \(X\cap M\), \(X\in\mathcal L_M(\mathcal A)\).
Fix coordinates in \(V\) and take a closed cube \(B\) containing
all these finitely many points. For \(P=M\cap B\) and every
\(Q\in\mathcal R(\mathcal A)\cup\mathcal L(\mathcal A)\), the set
\(Q\cap P\) is bounded and is nonempty precisely when
\(Q\cap M\ne\varnothing\). Hence, by
Lemma~\ref{lem:euler-characteristic}\ref{it:euler-additivity}
and~\ref{it:euler-polyhedron},
\[
 \chi_c(Q\cap P)=
 \begin{cases}
  1,&Q\cap M\ne\varnothing,\\
  0,&Q\cap M=\varnothing.
 \end{cases}
\]
Substitution into~\eqref{eq:arrangement-euler-closed}
gives~\eqref{eq:affine-closed-count}.

\smallskip
\noindent
\emph{Proof of~\eqref{eq:affine-open-count}.}
Take \(P=M\) in~\eqref{eq:arrangement-euler-open}.
Whenever \((\Int C)\cap M\) is nonempty, it is a ro-polyhedron
of dimension \(\dim M\), since it is given by strict affine
inequalities in \(M\) and is open in \(M\). Similarly, each
nonempty \(X\cap M\) is an affine subspace and hence a
ro-polyhedron of dimension \(\dim(X\cap M)\).
By Lemma~\ref{lem:euler-characteristic}\ref{it:euler-ro},
we obtain
\[
 (-1)^{\dim M}
 \#\{C\in\mathcal R(\mathcal A):(\Int C)\cap M\ne\varnothing\}
 =\sum_{X\in\mathcal L_M(\mathcal A)}
   \mu(X)(-1)^{\dim(X\cap M)}.
\]
Multiplying both sides by \((-1)^{\dim M}\) gives
\eqref{eq:affine-open-count}.

\smallskip
\noindent
\emph{Proof of~\eqref{eq:affine-bounded-count}.}
Suppose that \(\mathcal A\) is essential. Then no closed chamber
contains an affine line. Indeed, suppose that \(x+tv\in C\) for
all \(t\in\R\). For any \(H\in\mathcal A\), write
\(H=\{y\in V:\ell(y)=b\}\) with \(\ell\) linear. Since \(C\)
lies in one of the two closed half-spaces bounded by \(H\),
the expression \(\ell(x)-b+t\ell(v)\) is either nonnegative
for all \(t\in\R\) or nonpositive for all \(t\in\R\).
It follows that \(\ell(v)=0\). As this holds for every
\(H\in\mathcal A\), essentiality implies \(v=0\).

Consequently, no intersection \(C\cap M\) contains an affine
line. By Lemma~\ref{lem:euler-characteristic}\ref{it:euler-polyhedron},
each nonempty \(C\cap M\) contributes \(1\) if it is bounded
and \(0\) if it is unbounded. Taking \(P=M\) in
\eqref{eq:arrangement-euler-closed} and using
\(\chi_c(X\cap M)=(-1)^{\dim(X\cap M)}\) for
\(X\in\mathcal L_M(\mathcal A)\) proves
\eqref{eq:affine-bounded-count}.

\smallskip
\noindent
\emph{Proof of~\eqref{eq:affine-unbounded-count}.}
Subtracting~\eqref{eq:affine-bounded-count}
from~\eqref{eq:affine-closed-count}, we see that the number of
chambers with unbounded intersection with \(M\) equals
\[
 \sum_{X\in\mathcal L_M(\mathcal A)}
 |\mu(X)|\bigl(1-(-1)^{\dim(X\cap M)}\bigr).
\]
The factor in parentheses is \(2\) if \(\dim(X\cap M)\) is odd
and \(0\) otherwise.
\end{proof}

We now specialize Proposition~\ref{prop:affine-chamber-counts}
to \emph{central} arrangements, that is, arrangements all of
whose hyperplanes contain the origin. In this case, essentiality
means that \(\bigcap_{H\in\mathcal A}H=\{0\}\).

\begin{corollary}\label{cor:central-chamber-counts}
Let \(\mathcal A\) be a finite central essential hyperplane
arrangement in \(V\). Then, for every linear subspace
\(L\subseteq V\), we have
\begin{align}
 \#\{C\in\mathcal R(\mathcal A):C\cap L=\{0\}\}
 &=\sum_{X\in\mathcal L(\mathcal A)}
     |\mu(X)|(-1)^{\dim(X\cap L)},
 \label{eq:central-trivial-count}\\
 \#\{C\in\mathcal R(\mathcal A):(\Int C)\cap L\ne\varnothing\}
 &=(-1)^{\dim L}\sum_{X\in\mathcal L(\mathcal A)}
     \mu(X)(-1)^{\dim(X\cap L)},
 \label{eq:central-open-count}\\
 \#\{C\in\mathcal R(\mathcal A):C\cap L\ne\{0\}\}
 &=2\sum_{\substack{X\in\mathcal L(\mathcal A)\\
                    \dim(X\cap L)\text{ odd}}}|\mu(X)|.
 \label{eq:central-nontrivial-count}
\end{align}
\end{corollary}

\begin{proof}
Every flat contains the origin and hence intersects \(L\).
Moreover, \(C\cap L\) is a convex cone containing the origin.
It is bounded if and only if it equals \(\{0\}\), since together
with any nonzero vector it contains the entire ray generated by
that vector. Thus~\eqref{eq:central-trivial-count},
\eqref{eq:central-open-count} and~\eqref{eq:central-nontrivial-count}
follow from~\eqref{eq:affine-bounded-count},
\eqref{eq:affine-open-count} and~\eqref{eq:affine-unbounded-count},
respectively, with \(M=L\).
\end{proof}

\begin{remark}\label{rem:arrangement-counts-literature}
Taking \(M=V\) in~\eqref{eq:affine-closed-count}
and~\eqref{eq:affine-bounded-count} recovers the formulas of
Zaslavsky~\cite{Zaslavsky1975} for the total number of chambers
and the number of bounded chambers, respectively. See also
Stanley~\cite[Theorem~2.5]{Stanley2007}. Indeed, writing
\(\chi_{\mathcal A}(t):=\sum_{X\in\mathcal L(\mathcal A)}
\mu(X)t^{\dim X}\) for the characteristic polynomial of
\(\mathcal A\), we obtain from~\eqref{eq:arrangement-mobius-sign}
\begin{align*}
 \#\mathcal R(\mathcal A)&=(-1)^n\chi_{\mathcal A}(-1),\\
 \#\{C\in\mathcal R(\mathcal A):C\text{ is bounded}\}
 &=(-1)^n\chi_{\mathcal A}(1),
\end{align*}
where the second equality assumes that \(\mathcal A\) is essential.

For any convex polyhedron \(P\subseteq V\),
\eqref{eq:arrangement-euler-closed} also follows from
Beck and Zaslavsky~\cite[Theorem~9.1]{BeckZaslavsky2006}
by taking \(u=V\) and \(v(Q)=\chi_c(Q\cap P)\) for every union
\(Q\) of ro-cells of \(\mathcal A\). This is a normalized
valuation since it is additive on disjoint unions and vanishes
on the empty set. Taking \(P=\{x\}\) gives
\eqref{eq:arrangement-closed-indicators}. For the latter identity,
see also Backman, Manecke and Sanyal~\cite[Lemma~3.7 and
Remark~3.11 in the arXiv version]{BMS2024}.
\end{remark}

\subsection{Finite real reflection groups}\label{subsec:finite-reflection-groups}

Let \(V\) be an \(n\)-dimensional real Euclidean space.
The \emph{orthogonal reflection} \(s_H\) in a linear hyperplane
\(H\subseteq V\) fixes every point of \(H\) and acts as multiplication
by \(-1\) on \(H^\perp\). Thus \(s_H(y+z)=y-z\) for \(y\in H\)
and \(z\in H^\perp\). In particular, \(s_H^2=\mathrm{id}_V\)
and \(\det(s_H)=-1\).

A finite group \(G\) of orthogonal transformations of \(V\) is
called a \emph{finite real reflection group} if it is generated
by orthogonal reflections.
Its \emph{reflection arrangement} is the central arrangement
\[
 \mathcal A:=\{H\subseteq V:H\text{ is a linear hyperplane and }s_H\in G\}.
\]
For \(g\in G\) and \(H\in\mathcal A\), we have \(s_{gH}=gs_Hg^{-1}\),
since \(g\) maps \(H^\perp\) onto \((gH)^\perp\). Hence \(gH\)
also belongs to \(\mathcal A\). Thus each \(g\in G\) permutes
the hyperplanes of \(\mathcal A\) and consequently also its chambers.

For \(g\in G\), denote its \emph{fixed-point subspace} by
\(F_g:=\{x\in V:gx=x\}\). Our aim is to rewrite the sums over
flats in Corollary~\ref{cor:central-chamber-counts} as sums over
\(g\in G\) involving the subspaces \(F_g\).

Fix a closed chamber \(K\in\mathcal R(\mathcal A)\), called a
\emph{closed fundamental chamber}. We shall use two standard facts
about finite real reflection groups. See Brown~\cite[Chapter~I,
\S\,5A, p.~16, and \S\,5F, p.~24]{Brown1989}.
\begin{enumerate}[label=\textup{(\roman*)},ref=\textup{(\roman*)},leftmargin=*]
\item\label{it:reflection-chambers}
The map \(g\mapsto gK\) is a bijection from \(G\) onto
\(\mathcal R(\mathcal A)\).
\item\label{it:reflection-orbits}
For every \(x\in V\), the orbit \(Gx:=\{gx:g\in G\}\)
intersects \(K\) in exactly one point.
\end{enumerate}
Neither of these facts requires \(\mathcal A\) to be essential.

\begin{lemma}\label{lem:chamber-indicators-fixed-spaces}
For every \(x\in V\), we have
\begin{align}
 \sum_{g\in G}\ind_{gK}(x)
 &=\sum_{g\in G}\ind_{F_g}(x),
 \label{eq:closed-chamber-indicators}\\
 \sum_{g\in G}\ind_{\Int(gK)}(x)
 &=\sum_{g\in G}\det(g)\,\ind_{F_g}(x).
 \label{eq:open-chamber-indicators}
\end{align}
\end{lemma}

Identity~\eqref{eq:closed-chamber-indicators} was observed by
Bolotin and Zaporozhets~\cite[Remark~2.3]{BZ2026}.

\begin{proof}
Fix \(x\in V\) and denote its stabilizer by
\(G_x:=\{h\in G:hx=x\}\). Since \(x\in F_h\) if and only if
\(h\in G_x\), the right-hand sides of
\eqref{eq:closed-chamber-indicators} and~\eqref{eq:open-chamber-indicators}
are \(\#G_x\) and \(\sum_{h\in G_x}\det(h)\), respectively.

\smallskip
\noindent
\emph{Proof of~\eqref{eq:closed-chamber-indicators}.}
Let \(x^*\) be the unique point of \(Gx\cap K\) given
by~\ref{it:reflection-orbits}. For every \(g\in G\), we have
\[
 x\in gK
 \quad\Longleftrightarrow\quad g^{-1}x\in K
 \quad\Longleftrightarrow\quad g^{-1}x=x^*
 \quad\Longleftrightarrow\quad gx^*=x.
\]
Indeed, the second equivalence follows from \(g^{-1}x\in Gx\)
and the uniqueness of \(x^*\).

Choose \(g_0\in G\) with \(g_0x^*=x\). If \(gx^*=x\), then
\(gg_0^{-1}x=gx^*=x\), so \(gg_0^{-1}\in G_x\). Conversely,
if \(h\in G_x\), then \(hg_0x^*=hx=x\). Hence the maps
\(g\mapsto gg_0^{-1}\) and \(h\mapsto hg_0\) are mutually inverse
bijections between \(\{g\in G:x\in gK\}\) and \(G_x\).
This proves~\eqref{eq:closed-chamber-indicators}.

\smallskip
\noindent
\emph{Proof of~\eqref{eq:open-chamber-indicators}.}
Suppose first that \(x\) lies on none of the hyperplanes of
\(\mathcal A\). Then \(x\) belongs to exactly one open chamber
and to exactly one closed chamber, since the boundary of each
chamber is contained in the union of the hyperplanes.
By~\ref{it:reflection-chambers}, there is exactly one \(g\in G\)
with \(x\in\Int(gK)\). On the other hand,
\eqref{eq:closed-chamber-indicators} gives \(\#G_x=1\).
Thus the only element contributing to the right-hand side of
\eqref{eq:open-chamber-indicators} is the identity, whose
determinant is \(1\). Both sides are therefore equal to \(1\).

Suppose now that \(x\in H\) for some \(H\in\mathcal A\).
Then \(x\) belongs to no open chamber. Since \(s_Hx=x\),
the map \(h\mapsto s_Hh\) is an involution of \(G_x\).
It has no fixed points, since \(s_Hh=h\) would imply
\(s_H=\mathrm{id}_V\). The two elements of each pair contribute
opposite signs, since \(\det(s_Hh)=-\det(h)\). Consequently,
\(\sum_{h\in G_x}\det(h)=0\), and both sides of
\eqref{eq:open-chamber-indicators} vanish.
\end{proof}

Lemmas~\ref{lem:arrangement-indicators}
and~\ref{lem:chamber-indicators-fixed-spaces} express the number of
chambers containing a given point in two ways, as a sum over flats
and as a sum over group elements. Comparing the two sums will tell
us which subspaces occur as \(F_g\) and how often each of them occurs.

\begin{lemma}\label{lem:fixed-spaces-mobius}
The fixed-point subspaces of the elements of \(G\) are precisely
the flats of the reflection arrangement \(\mathcal A\), that is,
\begin{equation}\label{eq:fixed-spaces-flats}
 \{F_g:g\in G\}=\mathcal L(\mathcal A).
\end{equation}
Moreover, for every \(X\in\mathcal L(\mathcal A)\), we have
\begin{align}
 \#\{g\in G:F_g=X\}&=|\mu(X)|,
 \label{eq:fixed-space-multiplicity}\\
 \sum_{\substack{g\in G\\F_g=X}}\det(g)&=\mu(X).
 \label{eq:fixed-space-determinants}
\end{align}
\end{lemma}

\begin{proof}
By~\ref{it:reflection-chambers}, the left-hand sides of
\eqref{eq:arrangement-closed-indicators}
and~\eqref{eq:closed-chamber-indicators} coincide.
The same holds for~\eqref{eq:arrangement-open-indicators}
and~\eqref{eq:open-chamber-indicators}. Equating the respective
right-hand sides, we obtain
\begin{align}
 \sum_{g\in G}\ind_{F_g}
 &=\sum_{X\in\mathcal L(\mathcal A)}|\mu(X)|\,\ind_X,
 \label{eq:fixed-spaces-closed-comparison}\\
 \sum_{g\in G}\det(g)\,\ind_{F_g}
 &=\sum_{X\in\mathcal L(\mathcal A)}\mu(X)\,\ind_X.
 \label{eq:fixed-spaces-open-comparison}
\end{align}

To justify comparing coefficients, we first show that the
indicators of finitely many distinct linear subspaces
\(U_1,\ldots,U_m\) of \(V\) are linearly independent. Suppose that
\(\sum_{i=1}^m a_i\ind_{U_i}(x)=0\) for every \(x\in V\).
Choose \(U_j\) maximal with respect to inclusion. For every
\(i\ne j\), the intersection \(U_i\cap U_j\) is a proper linear
subspace of \(U_j\). Since finitely many such subspaces cannot
cover \(U_j\), we can choose a point of \(U_j\) belonging to
none of the other \(U_i\). Evaluating the identity at this point
gives \(a_j=0\). Removing this term and repeating the argument
shows that all coefficients vanish.

Apply this observation to the distinct subspaces in
\(\{F_g:g\in G\}\cup\mathcal L(\mathcal A)\). For any such
subspace \(U\), the coefficient of \(\ind_U\) on the left-hand
side of~\eqref{eq:fixed-spaces-closed-comparison} is the number
of \(g\in G\) with \(F_g=U\). On the right-hand side it is zero
if \(U\) is not a flat and equals \(|\mu(U)|>0\) if \(U\) is a
flat, by~\eqref{eq:arrangement-mobius-sign}. Equality of the
coefficients therefore proves both~\eqref{eq:fixed-spaces-flats}
and~\eqref{eq:fixed-space-multiplicity}.

Finally, for each flat \(X\), the coefficient of \(\ind_X\)
on the left-hand side of~\eqref{eq:fixed-spaces-open-comparison}
is the sum of \(\det(g)\) over all \(g\in G\) with \(F_g=X\).
Its coefficient on the right-hand side is \(\mu(X)\), which
proves~\eqref{eq:fixed-space-determinants}.
\end{proof}

For~\eqref{eq:fixed-space-multiplicity}, see also Aguiar and
Mahajan~\cite[Eq.~(5.10) and Lemma~5.17]{AguiarMahajan2017}.
Their map assigns to \(g\) the largest flat fixed pointwise
by \(g\). By~\eqref{eq:fixed-spaces-flats}, this flat is \(F_g\).

\begin{corollary}\label{lem:chamber-counts}
Let \(G\) be a finite real reflection group on \(V\) whose
reflection arrangement \(\mathcal A\) is essential, and let
\(K\) be a closed fundamental chamber. Then, for every linear
subspace \(L\subseteq V\), we have
\begin{align}
 \#\{g\in G:L\cap gK=\{0\}\}
 &=\sum_{g\in G}(-1)^{\dim(L\cap F_g)},
 \label{eq:closed-chamber-count}\\
 \#\{g\in G:L\cap\Int(gK)\ne\varnothing\}
 &=(-1)^{\dim L}\sum_{g\in G}\det(g)\,(-1)^{\dim(L\cap F_g)},
 \label{eq:open-chamber-count}\\
 \#\{g\in G:L\cap gK\ne\{0\}\}
 &=2\#\{g\in G:\dim(L\cap F_g)\text{ is odd}\}.
 \label{eq:nontrivial-chamber-count}
\end{align}
\end{corollary}

\begin{proof}
By~\ref{it:reflection-chambers}, as \(g\) ranges over \(G\),
the chambers \(gK\) run through \(\mathcal R(\mathcal A)\)
exactly once. Hence the three left-hand sides coincide with
those of~\eqref{eq:central-trivial-count},
\eqref{eq:central-open-count} and~\eqref{eq:central-nontrivial-count},
respectively.

To rewrite the right-hand sides, group the elements of \(G\)
according to their fixed-point subspaces. By
Lemma~\ref{lem:fixed-spaces-mobius}, for every function
\(f:\mathcal L(\mathcal A)\to\R\) we have
\begin{align*}
 \sum_{g\in G}f(F_g)
 &=\sum_{X\in\mathcal L(\mathcal A)}
      f(X)\,\#\{g\in G:F_g=X\}
   =\sum_{X\in\mathcal L(\mathcal A)}|\mu(X)|\,f(X),\\
 \sum_{g\in G}\det(g)\,f(F_g)
 &=\sum_{X\in\mathcal L(\mathcal A)}
      f(X)\sum_{\substack{g\in G\\F_g=X}}\det(g)
   =\sum_{X\in\mathcal L(\mathcal A)}\mu(X)\,f(X).
\end{align*}
Taking \(f(X)=(-1)^{\dim(L\cap X)}\) in the first and second
identities gives~\eqref{eq:closed-chamber-count}
and~\eqref{eq:open-chamber-count}, respectively.
To obtain~\eqref{eq:nontrivial-chamber-count}, use the first
identity with \(f(X)=1\) if \(\dim(L\cap X)\) is odd and \(f(X)=0\)
otherwise, and multiply both sides by \(2\).
\end{proof}

\section{Proof of Theorem~\ref{thm:non-absorption}}\label{sec:proof}

We work under the assumptions of Theorem~\ref{thm:non-absorption}.
Thus \(d\ge2\) is fixed and \(\xi_1,\xi_2,\ldots\) are i.i.d.\
random vectors in \(\R^d\). Their common distribution is symmetric
about the origin and its support linearly spans \(\R^d\).
Recall that \(S_0=0\), \(S_k=\xi_1+\cdots+\xi_k\) for \(k\ge1\)
and \(H_n=\conv(S_1,\ldots,S_n)\). In the notation
of~\eqref{eq:non-absorption}, we have, for \(n\ge1\),
\[
 p_n=\PP[0\notin H_n],\qquad q_n=\PP[0\notin\Int H_n].
\]
Here and below, the interior of \(H_n\) is taken in \(\R^d\).
We put \(p_0=q_0=1\).

We first associate with the increments \(\xi_1,\ldots,\xi_n\)
a random linear subspace \(L\) of \(\R^n\). To compute \(p_n\),
we count the closed Weyl chambers of type \(B_n\) that meet \(L\)
only at the origin. To compute \(1-q_n\), we count the open Weyl
chambers that meet \(L\), taking the count to be zero if the
increments fail to span \(\R^d\).

Corollary~\ref{lem:chamber-counts} expresses both chamber counts
as sums over signed permutations. In Subsection~\ref{subsec:cycle-ranks}
we use the cycle decomposition of these permutations to express
\(p_n\) and \(q_n\) in terms of sums of increments over cycles.
We then give the number of steps of the walk a geometric
distribution. This makes the numbers of cycles of different
lengths independent and allows us to separate the contribution
of zero cycle sums from that of linear dependencies among the
nonzero cycle sums.

\subsection{Non-absorption probabilities and Weyl chambers of type
\texorpdfstring{\(B_n\)}{B\string_n}}\label{subsec:weyl-chambers}

Fix \(n\ge1\). Let \(B_n\) be the group of signed permutations
of the coordinates of \(\R^n\). Denoting the standard basis vectors
of \(\R^n\) by \(\mathbf e_1,\ldots,\mathbf e_n\), we can write
each \(b\in B_n\) uniquely in the form
\begin{equation}\label{eq:signed-permutation}
 b\mathbf e_i=\varepsilon_i\mathbf e_{\sigma(i)},
 \qquad i=1,\ldots,n,
\end{equation}
where \(\sigma\) is a permutation of \(\{1,\ldots,n\}\) and
\(\varepsilon_1,\ldots,\varepsilon_n\in\{-1,1\}\).
In particular, \(\#B_n=2^n n!\).

\medskip
\noindent
\emph{The reflection arrangement and the Weyl chambers of type \(B_n\).}
The group \(B_n\) is generated by changes of sign of individual
coordinates and transpositions of pairs of coordinates. These
are orthogonal reflections, so \(B_n\) is a finite real reflection
group. Its reflection arrangement consists of the hyperplanes
\begin{equation}\label{eq:type-b-hyperplanes}
 x_i=0\quad(1\le i\le n),\qquad
 x_i=x_j\quad\text{and}\quad x_i=-x_j\quad(1\le i<j\le n).
\end{equation}
Indeed, the reflections in these three types of hyperplanes
change the sign of \(x_i\), interchange \(x_i\) and \(x_j\),
and replace \((x_i,x_j)\) by \((-x_j,-x_i)\), respectively,
leaving the remaining coordinates unchanged. Conversely, if
\(bx=x\), then~\eqref{eq:signed-permutation} implies that
\(x_{\sigma(i)}=\varepsilon_i x_i\) for all \(i\). Unless \(b\)
is the identity, at least one of these equations is nontrivial
and defines one of the hyperplanes in~\eqref{eq:type-b-hyperplanes}.
If \(b\) is a reflection, its fixed-point subspace is itself a
hyperplane and must therefore coincide with that hyperplane.
The arrangement is essential since the coordinate hyperplanes
alone intersect only at the origin.

The inequalities \(x_1>\cdots>x_n>0\) specify a side of each
hyperplane in~\eqref{eq:type-b-hyperplanes} and define an open
chamber. We take its closure as our closed fundamental chamber,
\[
 K:=\{x\in\R^n:x_1\ge\cdots\ge x_n\ge0\},\qquad
 \Int K=\{x\in\R^n:x_1>\cdots>x_n>0\}.
\]
By property~\ref{it:reflection-chambers} in
Subsection~\ref{subsec:finite-reflection-groups}, the closed
and open Weyl chambers of type \(B_n\) are the sets \(bK\)
and \(\Int(bK)=b(\Int K)\), respectively, with each chamber
occurring exactly once as \(b\) ranges over \(B_n\).

\medskip
\noindent
\emph{The convex hull and the fundamental chamber.}
The choice of \(K\) can be seen directly from a convex combination
\(\sum_{j=1}^n\lambda_j S_j\). The increment \(\xi_i\) occurs in
precisely the partial sums \(S_i,\ldots,S_n\), so its coefficient
is \(\lambda_i+\cdots+\lambda_n\). These coefficients are
nonnegative and nonincreasing in \(i\). We make this observation
precise in the following deterministic lemma.

\begin{lemma}\label{lem:hull-chambers}
Let \(\xi_1,\ldots,\xi_n\in\R^d\) be arbitrary vectors, let
\(S_j=\xi_1+\cdots+\xi_j\) for \(1\le j\le n\), and put
\(H_n=\conv(S_1,\ldots,S_n)\). Define the linear map
\(A:\R^n\to\R^d\) by \(A\mathbf e_i=\xi_i\) for \(1\le i\le n\)
and put
\[
 L:=\ker A,\qquad
 W_n:=A(\R^n)=\spanop\{\xi_1,\ldots,\xi_n\}.
\]
Then
\begin{align}
 0\notin H_n
 &\quad\Longleftrightarrow\quad L\cap K=\{0\},
 \label{eq:hull-closed-chamber}\\
 0\in\Int H_n
 &\quad\Longleftrightarrow\quad
 W_n=\R^d\ \text{ and }\ L\cap\Int K\ne\varnothing.
 \label{eq:hull-open-chamber}
\end{align}
\end{lemma}

\begin{proof}
\emph{Proof of~\eqref{eq:hull-closed-chamber}.}
Compare the proof of Lemma~6.1 in~\cite{KVZ2017}.
The matrix of \(A\) in the standard bases of \(\R^n\) and
\(\R^d\) has columns \(\xi_1,\ldots,\xi_n\).
For \(x=(x_1,\ldots,x_n)\in\R^n\), set \(x_{n+1}:=0\).
Since \(S_0=0\), we have
\begin{equation}\label{eq:partial-sum-coefficients}
 Ax=\sum_{j=1}^n x_j\xi_j
   =\sum_{j=1}^n x_j(S_j-S_{j-1})
   =\sum_{j=1}^n(x_j-x_{j+1})S_j.
\end{equation}

Every nonzero \(x\in K\) has \(x_1>0\). Thus, if \(L\cap K\)
contains a nonzero vector, we can divide it by its first coordinate
to obtain a vector \(x\in L\cap K\) with \(x_1=1\).
Putting \(\lambda_j:=x_j-x_{j+1}\) for \(1\le j\le n\), we obtain
\[
 \lambda_j\ge0,\qquad
 \sum_{j=1}^n\lambda_j=x_1=1,\qquad
 \sum_{j=1}^n\lambda_j S_j=Ax=0.
\]
We have thus expressed the origin as a convex combination of
\(S_1,\ldots,S_n\), so \(0\in H_n\).

Conversely, if \(0\in H_n\), choose \(\lambda_1,\ldots,\lambda_n\ge0\)
such that \(\sum_{j=1}^n\lambda_j=1\) and
\(\sum_{j=1}^n\lambda_j S_j=0\). Define \(x\in\R^n\) by
\begin{equation}\label{eq:chamber-tail-sums}
 x_j:=\sum_{i=j}^n\lambda_i,\qquad j=1,\ldots,n.
\end{equation}
Then \(x_1=1\) and \(x_j-x_{j+1}=\lambda_j\ge0\) for all \(j\),
so \(x\in K\setminus\{0\}\). By~\eqref{eq:partial-sum-coefficients},
\(Ax=\sum_{j=1}^n\lambda_j S_j=0\). Hence \(L\cap K\) contains
a nonzero vector. Taking complements proves~\eqref{eq:hull-closed-chamber}.

\smallskip
\noindent
\emph{Proof of~\eqref{eq:hull-open-chamber}.}
As before, we may normalize any \(x\in L\cap\Int K\) to have
\(x_1=1\). This time the differences \(\lambda_j=x_j-x_{j+1}\)
are strictly positive. Conversely, strictly positive weights
in~\eqref{eq:chamber-tail-sums} give \(x_1>\cdots>x_n>0\).
Thus, by~\eqref{eq:partial-sum-coefficients},
\(L\cap\Int K\ne\varnothing\) if and only if there exist
coefficients satisfying
\begin{equation}\label{eq:strictly-positive-weights}
 \lambda_1,\ldots,\lambda_n>0,\qquad
 \sum_{j=1}^n\lambda_j=1,\qquad
 \sum_{j=1}^n\lambda_j S_j=0.
\end{equation}
Also, \(W_n=\spanop\{S_1,\ldots,S_n\}\), since each \(S_j\)
is a sum of increments and each \(\xi_j\) equals \(S_j-S_{j-1}\).

Suppose first that \(0\in\Int H_n\). Then \(H_n\) contains an
open ball centered at the origin. Since \(H_n\subseteq W_n\),
this implies \(W_n=\R^d\). Moreover, we can choose \(\delta>0\)
so small that \(-\delta\sum_{j=1}^n S_j\) belongs to this ball.
Writing this point as a convex combination of \(S_1,\ldots,S_n\)
gives
\[
 -\delta\sum_{j=1}^n S_j=\sum_{j=1}^n\mu_j S_j,\qquad
 \mu_j\ge0,\qquad \sum_{j=1}^n\mu_j=1.
\]
It follows that \(\sum_{j=1}^n(\mu_j+\delta)S_j=0\).
The coefficients \(\mu_j+\delta\) are all strictly positive and
sum to \(1+n\delta\). Thus the weights
\(\lambda_j:=(\mu_j+\delta)/(1+n\delta)\), \(1\le j\le n\), satisfy
\eqref{eq:strictly-positive-weights}, proving
\(L\cap\Int K\ne\varnothing\).

Conversely, suppose that \(W_n=\R^d\) and
\(L\cap\Int K\ne\varnothing\). Choose coefficients satisfying
\eqref{eq:strictly-positive-weights}. In particular, \(0\in H_n\).
If \(0\) were a boundary point of \(H_n\), the supporting hyperplane
theorem would give a nonzero vector \(u\in\R^d\) such that
\(\langle u,S_j\rangle\ge0\) for every \(j\). But
\[
 0=\left\langle u,\sum_{j=1}^n\lambda_j S_j\right\rangle
  =\sum_{j=1}^n\lambda_j\langle u,S_j\rangle.
\]
Since every \(\lambda_j\) is strictly positive, we must have
\(\langle u,S_j\rangle=0\) for all \(j\). This would imply
\(W_n=\spanop\{S_1,\ldots,S_n\}\subseteq u^\perp\), contradicting
\(W_n=\R^d\). Hence \(0\in\Int H_n\).
\end{proof}

\medskip
\noindent
\emph{Averaging over the Weyl chambers.}
We return to the random walk. The map \(A\) and the subspaces
\(L\) and \(W_n\) in Lemma~\ref{lem:hull-chambers} are now random.
The joint distribution of the increments is invariant under
permutations and changes of sign. This allows us to replace the
fundamental chamber \(K\) by any of the \(2^n n!\) closed Weyl
chambers \(bK\) and then average over \(b\in B_n\).

\begin{lemma}\label{lem:weyl-chamber-averages}
Let \(A\mathbf e_i=\xi_i\) for \(1\le i\le n\), \(L=\ker A\)
and \(W_n=A(\R^n)\). Then
\begin{align}
 p_n
 &=\E\left[
   \frac{\#\{b\in B_n:L\cap bK=\{0\}\}}{2^n n!}
   \right],
 \label{eq:weyl-chamber-average-p}\\
 1-q_n
 &=\E\left[
   \ind_{\{W_n=\R^d\}}\,
   \frac{\#\{b\in B_n:L\cap\Int(bK)\ne\varnothing\}}{2^n n!}
   \right].
 \label{eq:weyl-chamber-average-q}
\end{align}
\end{lemma}

For~\eqref{eq:weyl-chamber-average-p}, compare
\cite[Eqs.~(56)--(57)]{KVZ2017}, where the closed chambers
meeting the kernel outside the origin are counted.

\begin{proof}
Fix \(b\in B_n\) and write it in the form~\eqref{eq:signed-permutation}.
The \(i\)th column of the matrix of \(Ab\) is
\[
 (Ab)\mathbf e_i=A(\varepsilon_i\mathbf e_{\sigma(i)})
 =\varepsilon_i\xi_{\sigma(i)}.
\]
Independence and identical distribution of the increments imply
that permuting them preserves their joint distribution. Since
each increment is symmetric about the origin and the increments
are independent, changing any of their signs also preserves this
distribution. It follows that \(Ab\eqD A\).

We next determine the kernel and the image of \(Ab\) for each
realization of \(A\). Since \(b\) is invertible, we have
\[
 \ker(Ab)=\{x\in\R^n:bx\in L\}=b^{-1}L,\qquad
 (Ab)(\R^n)=A(\R^n)=W_n.
\]
In particular, the pair consisting of the kernel and the image
has the same distribution for \(A\) and \(Ab\), that is,
\((L,W_n)\eqD(b^{-1}L,W_n)\). Moreover, applying \(b\) to the
intersections with the two fundamental chambers gives
\[
 b(b^{-1}L\cap K)=L\cap bK,\qquad
 b(b^{-1}L\cap\Int K)=L\cap\Int(bK).
\]
Using~\eqref{eq:hull-closed-chamber} and~\eqref{eq:hull-open-chamber}
for the first equality in each of the following calculations,
we obtain
\begin{align*}
 p_n
 &=\PP[L\cap K=\{0\}]
  =\PP[b^{-1}L\cap K=\{0\}]
  =\PP[L\cap bK=\{0\}],\\
 1-q_n
 &=\PP[W_n=\R^d,\,L\cap\Int K\ne\varnothing]\\
 &=\PP[W_n=\R^d,\,b^{-1}L\cap\Int K\ne\varnothing]\\
 &=\PP[W_n=\R^d,\,L\cap\Int(bK)\ne\varnothing].
\end{align*}

These equalities hold for every fixed \(b\in B_n\). Taking the
arithmetic mean over \(B_n\) and writing each probability as
the expectation of an indicator, we obtain
\begin{align*}
 p_n
 &=\E\left[\frac1{2^n n!}
   \sum_{b\in B_n}\ind_{\{L\cap bK=\{0\}\}}\right],\\
 1-q_n
 &=\E\left[\ind_{\{W_n=\R^d\}}\frac1{2^n n!}
   \sum_{b\in B_n}\ind_{\{L\cap\Int(bK)\ne\varnothing\}}\right].
\end{align*}
Here we have taken \(\ind_{\{W_n=\R^d\}}\) outside the sum
because \(W_n\) is the same for all \(b\). The two sums count
exactly the signed permutations in the numerators
of~\eqref{eq:weyl-chamber-average-p}
and~\eqref{eq:weyl-chamber-average-q}, respectively.
\end{proof}

\medskip
\noindent
\emph{Application of Corollary~\ref{lem:chamber-counts}.}
For \(b\in B_n\), recall that \(F_b=\{x\in\R^n:bx=x\}\)
is the fixed-point subspace of \(b\). Since the reflection
arrangement of \(B_n\) is essential, we can apply
\eqref{eq:closed-chamber-count} and~\eqref{eq:open-chamber-count}
to \(L=\ker A\) for every realization of the increments.
Substituting the resulting counts into
\eqref{eq:weyl-chamber-average-p}
and~\eqref{eq:weyl-chamber-average-q}, respectively, gives
\begin{align}
 p_n
 &=\E\left[\frac1{2^n n!}
   \sum_{b\in B_n}(-1)^{\dim(L\cap F_b)}\right],
 \label{eq:fixed-space-average-p}\\
 1-q_n
 &=\E\left[\ind_{\{W_n=\R^d\}}\frac1{2^n n!}
   \sum_{b\in B_n}(-1)^{\dim L+\dim(L\cap F_b)}\det(b)\right].
 \label{eq:fixed-space-average-q}
\end{align}

Let \(g\) be uniformly distributed on \(B_n\) and independent
of the walk. Conditionally on \(A\), the subspaces \(L\) and
\(W_n\) are fixed and \(\PP[g=b\mid A]=1/(2^n n!)\) for every
\(b\in B_n\). Thus the averages over \(b\) in
\eqref{eq:fixed-space-average-p} and~\eqref{eq:fixed-space-average-q}
are the conditional expectations given \(A\) of the corresponding
summands evaluated at \(g\). Taking expectations gives
\begin{align}
 p_n
 &=\E\big[(-1)^{\dim(L\cap F_g)}\big],
 \label{eq:fixed-space-p}\\
 1-q_n
 &=\E\big[\ind_{\{W_n=\R^d\}}\,
     (-1)^{\dim L+\dim(L\cap F_g)}\det(g)\big].
 \label{eq:fixed-space-q}
\end{align}
The expectations in~\eqref{eq:fixed-space-p}
and~\eqref{eq:fixed-space-q} are taken over both the walk and
the signed permutation \(g\). Our next step is to express
\(\dim(L\cap F_g)\) and \(\det(g)\) in terms of the cycles
of the permutation underlying \(g\).

\subsection{A representation in terms of permutation cycles}
\label{subsec:cycle-ranks}

Recall that \(A:\R^n\to\R^d\) is given by \(A\mathbf e_i=\xi_i\),
\(L=\ker A\) and \(W_n=A(\R^n)\). To evaluate the expectations
in~\eqref{eq:fixed-space-p} and~\eqref{eq:fixed-space-q}, we first
describe the fixed-point subspace \(F_g\) of a signed permutation
\(g\in B_n\). We shall see that each cycle of the underlying
permutation contributes either one dimension or none to \(F_g\).
If \(g\) is uniform on \(B_n\), then, conditionally on the
underlying permutation, these contributions are independent
and each of the two possibilities has probability \(1/2\).

\medskip
\noindent
\emph{Positive and negative cycles.}
For the moment, fix \(g\in B_n\) and write, as
in~\eqref{eq:signed-permutation},
\[
 g\mathbf e_i=\varepsilon_i\mathbf e_{\sigma(i)},
 \qquad \varepsilon_i\in\{-1,1\},\qquad i=1,\ldots,n.
\]
Let \(\mathcal C(\sigma)\) be the set of cycles of \(\sigma\),
including cycles of length one. For each \(C\in\mathcal C(\sigma)\),
put \(\varepsilon(C):=\prod_{i\in C}\varepsilon_i\). We call
\(C\) \emph{positive} if \(\varepsilon(C)=1\) and \emph{negative}
if \(\varepsilon(C)=-1\). Denote the set of positive cycles
and their number by
\begin{equation}\label{eq:positive-cycles}
 \mathcal C_+(g):=\{C\in\mathcal C(\sigma):\varepsilon(C)=1\},
 \qquad M_g:=\#\mathcal C_+(g).
\end{equation}

Write each cycle \(C=(i_1,\ldots,i_k)\) starting with
\(i_1=\min C\), so that \(\sigma(i_j)=i_{j+1}\) for \(1\le j<k\)
and \(\sigma(i_k)=i_1\). Starting with \(+1\) at \(i_1\), multiply
successively by the signs encountered along the cycle. This defines
the signs
\begin{equation}\label{eq:cycle-basis-signs}
 \eta_{i_1}:=1,\qquad
 \eta_{i_j}:=\prod_{\ell=1}^{j-1}\varepsilon_{i_\ell},
 \qquad 2\le j\le k.
\end{equation}
Doing this for every cycle defines \(\eta_1,\ldots,\eta_n\)
as functions of \(g\) alone.

\begin{lemma}\label{lem:signed-permutation-cycles}
For every \(g\in B_n\), the vectors
\begin{equation}\label{eq:fixed-space-basis}
 v_C:=\sum_{i\in C}\eta_i\mathbf e_i,\qquad C\in\mathcal C_+(g),
\end{equation}
form a basis of \(F_g=\{x\in\R^n:gx=x\}\). Moreover,
\begin{equation}\label{eq:signed-permutation-determinant}
 \dim F_g=M_g,\qquad \det(g)=(-1)^{n-M_g}.
\end{equation}
For every linear map \(A:\R^n\to\R^d\) with \(L=\ker A\),
\begin{equation}\label{eq:fixed-space-nullity}
 \dim(L\cap F_g)
 =M_g-\dim A(F_g)
 =M_g-\dim\spanop\{Av_C:C\in\mathcal C_+(g)\},
\end{equation}
where \(\spanop\varnothing=\{0\}\).
\end{lemma}

\begin{proof}
\emph{A basis of \(F_g\).}
For \(x=\sum_{i=1}^n x_i\mathbf e_i\), we have
\(gx=\sum_{i=1}^n\varepsilon_i x_i\mathbf e_{\sigma(i)}\).
Comparing the coefficients of \(\mathbf e_{\sigma(i)}\) in
\(x\) and \(gx\), we obtain
\begin{equation}\label{eq:fixed-vector-coordinates}
 x\in F_g\quad\Longleftrightarrow\quad
 x_{\sigma(i)}=\varepsilon_i x_i
 \quad\text{for all }i=1,\ldots,n.
\end{equation}
Fix a cycle \(C=(i_1,\ldots,i_k)\). The first \(k-1\) equations
along this cycle determine all its coordinates in terms of
\(x_{i_1}\). Indeed, by~\eqref{eq:cycle-basis-signs},
\[
 x_{i_j}=\varepsilon_{i_{j-1}}x_{i_{j-1}}
        =\cdots=\eta_{i_j}x_{i_1},\qquad 2\le j\le k.
\]
The last equation, which brings us back to \(i_1\), reads
\[
 x_{i_1}=\varepsilon_{i_k}x_{i_k}=\varepsilon(C)x_{i_1}.
\]
If \(C\) is negative, this forces \(x_{i_1}=0\), so all
coordinates indexed by \(C\) vanish. If \(C\) is positive,
the last equation holds for every choice of \(x_{i_1}\).
In this case, the part of \(x\) supported on \(C\) is
\(\sum_{i\in C}x_i\mathbf e_i=x_{i_1}v_C\).

The equations for distinct cycles involve disjoint sets of
coordinates. Hence the general solution of~\eqref{eq:fixed-vector-coordinates}
is \(x=\sum_{C\in\mathcal C_+(g)}t_Cv_C\), with one arbitrary
coefficient \(t_C\in\R\) for each positive cycle. These coefficients
are unique, since \(t_C=x_{\min C}\). This proves the assertion
about the basis and shows that \(\dim F_g=M_g\).

\smallskip
\noindent
\emph{The determinant of \(g\).}
The matrix of \(g\) is obtained from the permutation matrix of
\(\sigma\) by multiplying its \(i\)th column by \(\varepsilon_i\)
for each \(i\). A cycle of length \(k\) is a product of \(k-1\)
transpositions and therefore contributes a factor \((-1)^{k-1}\)
to the determinant of the permutation matrix. It follows that
\[
 \det(g)=\prod_{C\in\mathcal C(\sigma)}
           \bigl((-1)^{|C|-1}\varepsilon(C)\bigr).
\]
A positive cycle contributes \((-1)^{|C|-1}\) and a negative
cycle contributes \((-1)^{|C|}\). Since the cycle lengths sum
to \(n\) and there are \(M_g\) positive cycles, the product is
\((-1)^{n-M_g}\), as claimed in~\eqref{eq:signed-permutation-determinant}.

\smallskip
\noindent
\emph{The dimension of \(L\cap F_g\).}
The restriction of \(A\) to \(F_g\) has kernel \(L\cap F_g\)
and image \(A(F_g)\). The rank-nullity theorem gives
\(\dim(L\cap F_g)=\dim F_g-\dim A(F_g)\). Since the images
of the basis vectors in~\eqref{eq:fixed-space-basis} span
\(A(F_g)\), this proves~\eqref{eq:fixed-space-nullity}.
\end{proof}

For the map \(A\) associated with the walk, the images of the
basis vectors are the signed sums
\begin{equation}\label{eq:signed-cycle-sums}
 Av_C=\sum_{i\in C}\eta_i\xi_i,\qquad C\in\mathcal C_+(g).
\end{equation}
For example, consider the cycle \(C=(1,2,3)\) with
\((\varepsilon_1,\varepsilon_2,\varepsilon_3)=(-1,1,-1)\).
The equations \(x_2=-x_1\), \(x_3=x_2\) and \(x_1=-x_3\) leave
\(x_1\) free. Thus \(C\) is positive, \(v_C=\mathbf e_1-\mathbf e_2-\mathbf e_3\)
and \(Av_C=\xi_1-\xi_2-\xi_3\). Changing only \(\varepsilon_3\)
to \(1\) would give \(x_1=x_3=-x_1\), forcing all three
coordinates to vanish.

\medskip
\noindent
\emph{A random selection of cycles.}
We now return to a uniform random \(g\in B_n\) independent of
the walk. The positive cycles can be obtained by retaining each
cycle of \(\sigma\) independently with probability \(1/2\).
Moreover, symmetry of the increments will allow us to replace
the signed sums in~\eqref{eq:signed-cycle-sums} by ordinary
sums of increments.

\begin{proposition}\label{prop:cycle-ranks}
Fix \(n\ge1\) and let \(\xi_1,\ldots,\xi_n\) be i.i.d.\ random
vectors in \(\R^d\) whose common distribution is symmetric about
the origin. Let \(\sigma\) be a uniform random permutation
of \(\{1,\ldots,n\}\), independent of the walk. For every cycle
\(C\in\mathcal C(\sigma)\), put \(S_C:=\sum_{i\in C}\xi_i\).
Given \(\sigma\), retain each cycle with probability \(1/2\),
making the choices independently of one another and of the walk.
Denote the set of retained cycles by \(\mathcal C_+\) and put
\begin{equation}\label{eq:cycle-rank-notation}
 M:=\#\mathcal C_+,\qquad
 R:=\dim\spanop\{S_C:C\in\mathcal C_+\},\qquad
 W_n:=\spanop\{\xi_1,\ldots,\xi_n\},
\end{equation}
where \(\spanop\varnothing=\{0\}\). Then
\begin{align}
 p_n&=\E\big[(-1)^{M-R}\big],
 \label{eq:cycle-rank-p}\\
 q_n&=1-\E\big[(-1)^{d-R}\ind_{\{W_n=\R^d\}}\big].
 \label{eq:cycle-rank-q}
\end{align}
\end{proposition}

\begin{proof}
We shall show that, for the uniform signed permutation \(g\)
appearing in~\eqref{eq:fixed-space-p} and~\eqref{eq:fixed-space-q},
\begin{equation}\label{eq:fixed-space-cycle-distribution}
 \bigl(\dim(L\cap F_g),\det(g),W_n\bigr)
 \eqD \bigl(M-R,(-1)^{n-M},W_n\bigr).
\end{equation}
We include \(W_n\) in this identity because the expectation
in~\eqref{eq:fixed-space-q} involves the event \(\{W_n=\R^d\}\).

\smallskip
\noindent
\emph{Selection of the cycles.}
Write \(g\mathbf e_i=\varepsilon_i\mathbf e_{\sigma(i)}\).
Each of the \(n!\) permutations \(\sigma\) occurs with exactly
\(2^n\) choices of the signs. Hence \(\sigma\) is uniform and,
conditionally on \(\sigma\), the signs \(\varepsilon_1,\ldots,\varepsilon_n\)
are independent and take the values \(1\) and \(-1\) with equal
probabilities. For each cycle \(C\), changing the sign of
\(\varepsilon_{\min C}\) interchanges the two possible values of
\(\varepsilon(C)\). Thus \(\varepsilon(C)=1\) with conditional
probability \(1/2\). The products \(\varepsilon(C)\) for distinct
cycles are conditionally independent since they involve disjoint
sets of signs. Also, \(g\) is independent of the walk. We may
therefore realize the selection in Proposition~\ref{prop:cycle-ranks}
by taking \(\mathcal C_+=\mathcal C_+(g)\), in which case \(M=M_g\).

\smallskip
\noindent
\emph{Removing the signs from the cycle sums.}
Condition on \(g\). The cycles in \(\mathcal C_+\) and the signs
\(\eta_1,\ldots,\eta_n\) in~\eqref{eq:cycle-basis-signs} are now
fixed. Since the walk is independent of \(g\), the increments
remain independent and symmetric under this conditioning. Hence,
conditionally on \(g\),
\[
 (\eta_1\xi_1,\ldots,\eta_n\xi_n)\eqD(\xi_1,\ldots,\xi_n).
\]
Replacing each \(\xi_i\) by \(\eta_i\xi_i\) transforms \(S_C\)
into \(Av_C\) simultaneously for every \(C\in\mathcal C_+\),
by~\eqref{eq:signed-cycle-sums}. At the same time, this replacement
leaves \(W_n\) unchanged, since
\[
 \spanop\{\eta_1\xi_1,\ldots,\eta_n\xi_n\}
 =\spanop\{\xi_1,\ldots,\xi_n\}.
\]
Thus, still conditionally on \(g\), we obtain
\[
 \bigl((Av_C)_{C\in\mathcal C_+},W_n\bigr)
 \eqD \bigl((S_C)_{C\in\mathcal C_+},W_n\bigr).
\]
Taking the dimension of the span of each family of vectors, we
see that \((\dim A(F_g),W_n)\) and \((R,W_n)\) have the same
conditional distribution. Since \(M=M_g\) is determined by \(g\),
averaging over \(g\) yields
\[
 \bigl(M_g,\dim A(F_g),W_n\bigr)\eqD(M,R,W_n).
\]
By~\eqref{eq:signed-permutation-determinant}
and~\eqref{eq:fixed-space-nullity}, we therefore have
\begin{align*}
 \bigl(\dim(L\cap F_g),\det(g),W_n\bigr)
 =\bigl(M_g-\dim A(F_g),(-1)^{n-M_g},W_n\bigr)
 \eqD\bigl(M-R,(-1)^{n-M},W_n\bigr),
\end{align*}
which proves~\eqref{eq:fixed-space-cycle-distribution}.

\smallskip
\noindent
\emph{Conclusion of the proof.}
By~\eqref{eq:fixed-space-p} and~\eqref{eq:fixed-space-cycle-distribution},
\[
 p_n=\E\big[(-1)^{\dim(L\cap F_g)}\big]
    =\E\big[(-1)^{M-R}\big],
\]
which proves~\eqref{eq:cycle-rank-p}. On the event
\(\{W_n=\R^d\}\), the map \(A\) has rank \(d\), so
\(\dim L=n-d\). Therefore~\eqref{eq:fixed-space-q}
and~\eqref{eq:fixed-space-cycle-distribution} give
\begin{align*}
 1-q_n
 &=\E\big[\ind_{\{W_n=\R^d\}}\,
      (-1)^{n-d+\dim(L\cap F_g)}\det(g)\big]\\
 &=\E\big[\ind_{\{W_n=\R^d\}}\,
      (-1)^{n-d+M-R}(-1)^{n-M}\big]\\
 &=\E\big[\ind_{\{W_n=\R^d\}}\,(-1)^{d-R}\big],
\end{align*}
where the last equality holds because \(2n-d-R\) and \(d-R\)
differ by the even integer \(2(n-d)\). This proves~\eqref{eq:cycle-rank-q}.
\end{proof}

For \(n=0\), we take the empty permutation and put \(M=R=0\)
and \(W_0=\{0\}\). Then~\eqref{eq:cycle-rank-p}
and~\eqref{eq:cycle-rank-q} agree with our convention \(p_0=q_0=1\).

\begin{remark}[Comparison with a result of Bolotin and Zaporozhets]
\label{rem:bolotin-zaporozhets}
Bolotin and Zaporozhets~\cite[Eq.~(3.1)]{BZ2026} obtained another
representation of \(p_n\) in terms of permutation cycles.
In the notation of Proposition~\ref{prop:cycle-ranks}, they proved
that
\begin{equation}\label{eq:bolotin-zaporozhets}
 p_n=\PP[0\notin\conv(S_1,\ldots,S_n)]
 =\PP\big[0\notin\conv(S_C:C\in\mathcal C(\sigma))\big].
\end{equation}
Identity~\eqref{eq:bolotin-zaporozhets} holds for arbitrary
i.i.d.\ increments, without any symmetry or general position
assumption.
The right-hand side of~\eqref{eq:bolotin-zaporozhets} is itself
a non-absorption probability for the convex hull of the sums
over \emph{all} cycles of \(\sigma\).
Under the additional assumption of symmetry, the advantage
of~\eqref{eq:cycle-rank-p} is that the random variable inside
the expectation depends only on the number \(M\) of
\emph{retained} cycles and the rank \(R\) of their sums.
Moreover, Proposition~\ref{prop:cycle-ranks} also gives a
representation of \(q_n\), see~\eqref{eq:cycle-rank-q}.
As Bolotin and Zaporozhets point out
in~\cite[after Theorem~1.1]{BZ2026},
\eqref{eq:bolotin-zaporozhets} need not hold if both convex
hulls are replaced by their interiors.
\end{remark}

\subsection{The case of general position}
\label{subsec:general-position}
Suppose that \(n\ge1\) and that \(\PP[\xi_1\in H]=0\) for every
affine hyperplane \(H\subset\R^d\), as in~\eqref{eq:general-position}.
We show how Proposition~\ref{prop:cycle-ranks} yields the formula
of Kabluchko, Vysotsky and Zaporozhets~\cite[Theorem~1.1]{KVZ2017}
recalled in~\eqref{eq:kvz-exact}.

Conditionally on \(\sigma\) and \(\mathcal C_+\), the sums \(S_C\),
\(C\in\mathcal C_+\), are independent since the cycles are disjoint.
The distribution of each sum assigns probability zero to every
affine hyperplane.
Indeed, fixing all but one increment in the sum reduces the event
\(S_C\in H\) to the event that the remaining increment belongs to
a translate of \(H\). Thus, as we reveal the sums one at a time,
each new sum almost surely lies outside the span of its predecessors
as long as this span is a proper subspace of \(\R^d\).
Applying the same argument to the increments themselves gives
\[
 R=\min\{M,d\},\qquad \dim W_n=\min\{n,d\}
 \qquad\text{almost surely}.
\]

To determine the distribution of \(M\), let \(J:=\#\mathcal C(\sigma)\)
be the total number of cycles. Recall that
\(\E[u^J]=u(u+1)\cdots(u+n-1)/n!\).
Indeed, to extend a permutation of \(\{1,\ldots,j-1\}\) to one of
\(\{1,\ldots,j\}\), we can either make \(j\) a cycle of its own
or insert it after one of the \(j-1\) existing elements in its
cycle. Every permutation arises exactly once, since deleting
\(j\) recovers the preceding permutation and the position of
\(j\) specifies the choice made. A permutation with \(m\) cycles
thus gives one with \(m+1\) cycles and \(j-1\) with \(m\) cycles.
Consequently, its weight \(u^m\) gives rise to a total weight of
\(u^{m+1}+(j-1)u^m=(u+j-1)u^m\). Starting with the empty
permutation and dividing the total weight at step \(n\) by \(n!\)
gives the stated expression for \(\E[u^J]\).

Given \(J\), the number \(M\) has the binomial distribution with
parameters \(J\) and \(1/2\). Hence
\[
 \E[t^M]=\E\left[\left(\frac{1+t}{2}\right)^J\right]
 =\frac{1}{2^n n!}\prod_{j=1}^n(t+2j-1).
\]
Comparing coefficients of \(t^k\) and then setting \(t=-1\),
we obtain
\begin{equation}\label{eq:retained-cycle-distribution}
 \PP[M=k]=\frac{B(n,k)}{2^n n!},\qquad \E[(-1)^M]=0,
\end{equation}
where \(B(n,k)\) is the coefficient of \(t^k\) in
\(\prod_{j=1}^n(t+2j-1)\).

Put \(r:=\min\{M,d\}\). For \(n\ge d\), we have \(W_n=\R^d\)
almost surely. For \(n<d\), the indicator in~\eqref{eq:cycle-rank-q}
vanishes, but then \(r=M\) and
\(\E[(-1)^{d-r}]=(-1)^d\E[(-1)^M]=0\).
Thus in both cases~\eqref{eq:cycle-rank-p} and~\eqref{eq:cycle-rank-q}
give
\begin{equation}\label{eq:cycle-ranks-general-position}
 p_n=\E[(-1)^{M-r}],\qquad q_n=1-\E[(-1)^{d-r}].
\end{equation}
Since \(\E[(-1)^{M-d}]=0\), we may subtract \((-1)^{M-d}\)
inside the expectation for \(p_n\). Distinguishing between
\(M<d\) and \(M\ge d\), we obtain
\[
 (-1)^{M-r}-(-1)^{M-d}
 =1-(-1)^{d-r}
 =2\ind_{\{M<d,\,d-M\text{ odd}\}}.
\]
Taking expectations and using~\eqref{eq:retained-cycle-distribution},
we conclude that
\[
 p_n=q_n
 =2\sum_{j=0}^{\lfloor(d-1)/2\rfloor}\PP[M=d-1-2j]
 =\frac{2}{2^n n!}\sum_{j=0}^{\lfloor(d-1)/2\rfloor}B(n,d-1-2j)
 =u_{n,d}^{\mathrm{GP}},
\]
as claimed in~\eqref{eq:kvz-exact}.

\subsection{Randomization of the number of steps}
\label{subsec:randomization}

We now return to Proposition~\ref{prop:cycle-ranks}, which holds
without the general position assumption~\eqref{eq:general-position}.

Fix \(0<z<1\) and let \(N\) be a random variable independent of the
walk with \(\PP[N=n]=(1-z)z^n\) for \(n=0,1,\ldots\). Recalling that
\(p_0=q_0=1\), put
\begin{equation}\label{eq:geometric-averages}
 P(z):=\E[p_N]=(1-z)\sum_{n=0}^\infty p_nz^n,\qquad
 Q(z):=\E[q_N]=(1-z)\sum_{n=0}^\infty q_nz^n.
\end{equation}

Our strategy is to determine the asymptotics of \(P(z)\)
and \(Q(z)\) as \(z\uparrow1\). Since both sequences
\((p_n)_{n\ge0}\) and \((q_n)_{n\ge0}\) are nonincreasing,
we shall then be able to recover the asymptotics of \(p_n\)
and \(q_n\) as \(n\to\infty\) by applying the
Hardy--Littlewood--Karamata Tauberian theorem
(see Appendix~\ref{sec:appendix}) to the power series
\(P(z)/(1-z)\) and \(Q(z)/(1-z)\), respectively.

The advantage of replacing \(n\) by \(N\) is that, as we
shall see below, the numbers of cycles of different lengths
become independent. This will allow us to separate the
contribution of the zero cycle sums and to reduce the study
of both \(P(z)\) and \(Q(z)\) to a single estimate concerning
the rank of the nonzero cycle sums.

\medskip
Given \(N=n\), choose a uniform random permutation \(\sigma\) of
\(\{1,\ldots,n\}\) and retain each of its cycles with probability
\(1/2\), independently of the other cycles. The permutation and the
selection of cycles are independent of the walk. As in
Proposition~\ref{prop:cycle-ranks}, denote the set of retained cycles
by \(\mathcal C_+\) and put \(S_C:=\sum_{i\in C}\xi_i\). Recall that
\[
 M=\#\mathcal C_+,\qquad
 R=\dim\spanop\{S_C:C\in\mathcal C_+\},\qquad
 W_N=\spanop\{\xi_1,\ldots,\xi_N\}.
\]
For \(N=0\) we take the empty permutation, so that \(M=R=0\) and
\(W_N=\{0\}\). Applying~\eqref{eq:cycle-rank-p} and~\eqref{eq:cycle-rank-q}
conditionally on \(N\) and then taking expectations, we obtain
\begin{align}
 P(z)&=\E\big[(-1)^{M-R}\big],\label{eq:randomized-cycle-p}\\
 Q(z)&=1-\E\big[(-1)^{d-R}\ind_{\{W_N=\R^d\}}\big].
 \label{eq:randomized-cycle-q}
\end{align}

For \(k\ge1\), let \(K_k\) be the number of cycles of length \(k\)
in \(\sigma\) before the selection. For fixed \(N=n\), these counts
satisfy the constraint \(\sum_{k\ge1} kK_k=n\). For a Borel set
\(B\subseteq\R^d\), let
\[
 \Pi_z(B):=\#\{C\in\mathcal C_+:S_C\in B\}.
\]
Thus \(\Pi_z\) is a point process on \(\R^d\) whose points
are the retained cycle sums, counted with their multiplicities.
Denote by \(M_0\) and \(M_*\) the numbers of zero and nonzero
retained cycle sums, respectively, that is,
\begin{align*}
 M_0&:=\Pi_z(\{0\})
     =\#\{C\in\mathcal C_+:S_C=0\},\\
 M_*&:=\Pi_z(\R^d\setminus\{0\})
     =\#\{C\in\mathcal C_+:S_C\ne0\}.
\end{align*}
Clearly, \(M=M_0+M_*\) and the rank \(R\) is determined
by the nonzero retained cycle sums alone.

\begin{lemma}\label{lem:poisson-cycle-sums}
\begin{enumerate}[label=\textup{(\roman*)},ref=\textup{(\roman*)},leftmargin=*]
\item\label{it:poisson-cycle-counts}
The random variables \(K_1,K_2,\ldots\) are independent and
\(K_k\) has the Poisson distribution with mean \(z^k/k\).

\item\label{it:poisson-cycle-process}
The random counting measure \(\Pi_z\) is a Poisson point process
on \(\R^d\) with intensity measure
\begin{equation}\label{eq:cycle-sum-intensity}
 \mu_z(B)=\frac12\sum_{k=1}^\infty\frac{z^k}{k}\PP[S_k\in B],
 \qquad B\subseteq\R^d\text{ Borel}.
\end{equation}

\item\label{it:poisson-zero-nonzero}
The random variables \(M_0\) and \(M_*\) are independent and have
Poisson distributions with means
\begin{equation}\label{eq:poisson-means}
 \E M_0=\frac{D(z)}2,\qquad
 \lambda(z):=\E M_*=\frac12\left(\log\frac1{1-z}-D(z)\right),
 \qquad D(z):=\sum_{k=1}^\infty\frac{z^k}{k}\PP[S_k=0].
\end{equation}
Moreover, \(M_0\) is independent of the pair \((M_*,R)\).

\item\label{it:poisson-nonzero-law}
Given \(M_*=m\), the \(m\) nonzero retained cycle sums, listed
in uniform random order, are independent with common distribution
\begin{equation}\label{eq:nonzero-cycle-law}
 \rho_z(B):=\frac{\mu_z(B\setminus\{0\})}{\lambda(z)},
 \qquad B\subseteq\R^d\text{ Borel}.
\end{equation}
\end{enumerate}
\end{lemma}

\begin{proof}
\emph{Proof of~\ref{it:poisson-cycle-counts}.}
Let \((m_k)_{k\ge1}\) be a sequence of nonnegative integers with
only finitely many nonzero terms. Since \(\sum_{k\ge1}kK_k=N\),
the event that \(K_k=m_k\) for all \(k\ge1\) determines the value
of \(N\), namely \(n:=\sum_{k\ge1}km_k\).

The number of permutations of \(\{1,\ldots,n\}\) having exactly
\(m_k\) cycles of length \(k\) for every \(k\) is
\(n!/\prod_{k\ge1}(k^{m_k}m_k!)\). Indeed, arrange the \(n\) elements
in a row and divide the row into blocks of the prescribed lengths
in nondecreasing order. Reading each block as a cycle, we obtain
the same permutation under cyclic rotations within each block and
permutations of blocks of equal length. These account for the
factors \(k^{m_k}\) and \(m_k!\), respectively.

Multiplying the conditional probability of these cycle counts
given \(N=n\) by \(\PP[N=n]\), we obtain
\begin{align*}
 \PP[K_k=m_k\text{ for all }k\ge1]
 &=(1-z)z^n\prod_{k\ge1}\frac{1}{k^{m_k}m_k!}
 =(1-z)\prod_{k\ge1}\frac{(z^k/k)^{m_k}}{m_k!}
 =\prod_{k\ge1}\eee^{-z^k/k}\frac{(z^k/k)^{m_k}}{m_k!},
\end{align*}
where the last equality follows from
\(\sum_{k\ge1}z^k/k=\log(1/(1-z))\). The last product is the
probability of the same sequence of values for independent Poisson
random variables with means \(z^k/k\). Since the sum of these means
is finite, almost surely only finitely many of the Poisson variables
are nonzero. This proves~\ref{it:poisson-cycle-counts}.

\medskip
\noindent
\emph{Proof of~\ref{it:poisson-cycle-process}.}
We first consider cycles of a fixed length \(k\). Write
\(\Pi_{z,k}(B):=\#\{C\in\mathcal C_+:|C|=k,\ S_C\in B\}\).
Given \(\sigma\), the sums over distinct cycles are independent
because the cycles are disjoint, and \(S_C\eqD S_k\) if \(|C|=k\).
Fix pairwise disjoint Borel sets \(B_1,\ldots,B_s\) and numbers
\(t_1,\ldots,t_s\in[0,1]\). In the product
\(\prod_{j=1}^s t_j^{\Pi_{z,k}(B_j)}\), a cycle \(C\) of length \(k\)
contributes a factor \(t_j\) if it is retained and \(S_C\in B_j\).
This occurs with probability \(\frac12\PP[S_k\in B_j]\).
The remaining possibility is that the cycle contributes a factor
of \(1\), either because it is discarded or because its sum lies
outside \(\bigcup_{j=1}^s B_j\). By independence of the \(K_k\)
factors given \(\sigma\), we have
\[
 \E\left[\prod_{j=1}^s t_j^{\Pi_{z,k}(B_j)}
          \,\middle|\,\sigma\right]
 =\left(1+\frac12\sum_{j=1}^s\PP[S_k\in B_j](t_j-1)\right)^{K_k}.
\]
Recall that for a Poisson random variable \(X\) with mean \(a\),
\begin{equation}\label{eq:poisson-pgf}
 \E[t^X]=\sum_{m=0}^\infty t^m\eee^{-a}\frac{a^m}{m!}
        =\eee^{a(t-1)},\qquad -1\le t\le1.
\end{equation}
Taking expectations and using~\ref{it:poisson-cycle-counts}
and~\eqref{eq:poisson-pgf}, we obtain
\[
 \E\left[\prod_{j=1}^s t_j^{\Pi_{z,k}(B_j)}\right]
 =\prod_{j=1}^s
   \eee^{\frac{z^k}{2k}\PP[S_k\in B_j](t_j-1)}.
\]
This is the product of the probability generating functions of
Poisson random variables with means \(z^k\PP[S_k\in B_j]/(2k)\).
Hence the counts \(\Pi_{z,k}(B_1),\ldots,\Pi_{z,k}(B_s)\) are
independent and have these Poisson distributions.

The processes \(\Pi_{z,k}\), \(k\ge1\), are conditionally independent
given \(\sigma\), and the conditional law of \(\Pi_{z,k}\) depends
on \(\sigma\) only through \(K_k\). Since the \(K_k\) are independent
by~\ref{it:poisson-cycle-counts}, the processes are also independent
unconditionally. Summing the counts over \(k\), we see that
\(\Pi_z(B_1),\ldots,\Pi_z(B_s)\) are independent Poisson random
variables with means \(\mu_z(B_1),\ldots,\mu_z(B_s)\) given
by~\eqref{eq:cycle-sum-intensity}. This proves~\ref{it:poisson-cycle-process}.
The same construction shows that the pairs \((|C|,S_C)\),
\(C\in\mathcal C_+\), form a Poisson point process with intensity
measure assigning mass \(z^k\PP[S_k\in B]/(2k)\) to \(\{k\}\times B\).

\medskip
\noindent
\emph{Proof of~\ref{it:poisson-zero-nonzero}.}
The restrictions of \(\Pi_z\) to the disjoint sets \(\{0\}\) and
\(\R^d\setminus\{0\}\) are independent. Evaluating
\eqref{eq:cycle-sum-intensity} on these sets gives
\[
 \E M_0=\mu_z(\{0\})=\frac{D(z)}2,\qquad
 \E M_*=\mu_z(\R^d)-\mu_z(\{0\})
       =\frac12\log\frac1{1-z}-\frac{D(z)}2.
\]
In particular, \(\lambda(z)>0\), since the term with \(k=1\) in
\(\mu_z(\R^d\setminus\{0\})\) is \(\frac z2\PP[\xi_1\ne0]>0\).
Adding zero vectors to a family of vectors leaves its linear span
unchanged. Thus both \(M_*\) and \(R\) are determined by the
restriction of \(\Pi_z\) to \(\R^d\setminus\{0\}\), which proves
the independence of \(M_0\) and \((M_*,R)\).

\medskip
\noindent
\emph{Proof of~\ref{it:poisson-nonzero-law}.}
Let \(B_1,\ldots,B_s\) be a Borel partition of \(\R^d\setminus\{0\}\)
and let \(m_1,\ldots,m_s\) be nonnegative integers with sum \(m\).
Since \(\sum_{j=1}^s\mu_z(B_j)=\lambda(z)\), we have
\begin{align*}
 \PP[\Pi_z(B_j)=m_j,\ 1\le j\le s\mid M_*=m]
 =\frac{\displaystyle\prod_{j=1}^s
       \left(\eee^{-\mu_z(B_j)}\frac{\mu_z(B_j)^{m_j}}{m_j!}\right)}
       {\eee^{-\lambda(z)}\lambda(z)^m/m!}
 =\frac{m!}{m_1!\cdots m_s!}\prod_{j=1}^s\rho_z(B_j)^{m_j}.
\end{align*}
In a uniform random ordering of the \(m\) points, all
\(m!/(m_1!\cdots m_s!)\) sequences of set indices with these
counts are equally likely. Thus each prescribed sequence has
probability \(\prod_{j=1}^s\rho_z(B_j)^{m_j}\) given \(M_*=m\).
Since the partition was arbitrary, this proves~\ref{it:poisson-nonzero-law}.
\end{proof}

A Poisson point process similar to \(\Pi_z\), obtained by
retaining all cycles of \(\sigma\), appears in the work of
Bolotin and Zaporozhets~\cite[Theorem~1.2]{BZ2026}.

\subsection{Asymptotics of \texorpdfstring{\(P(z)\) and \(Q(z)\)}{P(z) and Q(z)}}
\label{subsec:geometric-asymptotics}
Our aim in this and the following subsection is to establish
the asymptotics of \(P(z)\) and \(Q(z)\)
defined in~\eqref{eq:geometric-averages}. More precisely, we
shall prove that, as \(z\uparrow1\),
\begin{align}
 P(z)&\sim\frac{\eee^{-D/2}}{2^{d-2}(d-1)!}
       \sqrt{1-z}\left(\log\frac1{1-z}\right)^{d-1},
 \label{eq:geometric-p-asymptotics}\\
 Q(z)&\sim\frac{\eee^{D/2}}{2^{d-2}(d-1)!}
       \sqrt{1-z}\left(\log\frac1{1-z}\right)^{d-1}.
 \label{eq:geometric-q-asymptotics}
\end{align}
As explained in Subsection~\ref{subsec:randomization}, the
asymptotics of \(p_n\) and \(q_n\) will then follow by an
application of the Hardy--Littlewood--Karamata Tauberian theorem.

We first record the behaviour of the means \(\E M_0\) and
\(\E M_*\) in~\eqref{eq:poisson-means} as \(z\uparrow1\). Fix \(u\in\R^d\setminus\{0\}\). By symmetry and the
assumption on the support, \(\langle u,\xi_1\rangle\) is nondegenerate.
Applying~\eqref{eq:kr-atoms} to \(X_i=\langle u,\xi_i\rangle\) gives
\(\PP[S_k=0]\le\PP[\langle u,S_k\rangle=0]=O(k^{-1/2})\).
Consequently,
\begin{equation}\label{eq:poisson-means-limits}
 D(z)\uparrow D = \sum_{k=1}^\infty\frac{\PP[S_k=0]}{k} <\infty,\qquad
 \lambda(z)\sim\frac12\log\frac1{1-z},\qquad z\uparrow1.
\end{equation}

We now turn to the estimation of \(P(z)\) and \(Q(z)\)
as \(z\uparrow1\). As we shall see below, after a suitable
cancellation, the main contribution to both quantities comes
from the event that the nonzero retained cycle sums fail to
linearly span \(\R^d\), that is, from the event \(\{R<d\}\).

Suppose for a moment that \(R=\min\{M_*,d\}\) almost surely,
as would be the case under the general position
assumption~\eqref{eq:general-position}. Then the event
\(\{R<d\}\) would coincide with \(\{M_*\le d-1\}\).
Since \(M_*\) has a Poisson distribution with mean
\(\lambda(z)\to\infty\), we have
\[
 \PP[M_*\le d-1]\sim\PP[M_*=d-1],
 \qquad z\uparrow1.
\]
This motivates us to single out the event
\(\{M_*=R=d-1\}\) that there are exactly \(d-1\) nonzero
retained cycle sums and they are linearly independent.
Let
\begin{equation}\label{eq:exceptional-rank}
 \mathcal E_z:=\{R<d,\ (M_*,R)\ne(d-1,d-1)\},\qquad
 \Delta(z):=\PP[\mathcal E_z].
\end{equation}
Thus \(\mathcal E_z\) comprises all other configurations in
which the nonzero retained cycle sums fail to linearly span
\(\R^d\).

In the following lemma, we reduce the proof of
\eqref{eq:geometric-p-asymptotics}
and~\eqref{eq:geometric-q-asymptotics} to an estimate
of \(\Delta(z)\). The latter estimate will be established
in Subsection~\ref{subsec:linear-dependencies}.

\begin{lemma}\label{lem:geometric-reduction}
As \(z\uparrow1\), we have
\begin{align}
 P(z)&=2\eee^{-D(z)}\PP[M_*=d-1]+O\big(\Delta(z)+1-z\big),
 \label{eq:geometric-p-reduction}\\
 Q(z)&=2\PP[M_*=d-1]+O\big(\Delta(z)+1-z\big).
 \label{eq:geometric-q-reduction}
\end{align}
\end{lemma}

\begin{proof}
\emph{Contribution of the zero cycle sums.}
Since \(M=M_0+M_*\) and \(M_0\) is independent of \((M_*,R)\)
by Lemma~\ref{lem:poisson-cycle-sums}\ref{it:poisson-zero-nonzero},
we obtain from~\eqref{eq:randomized-cycle-p} that
\begin{equation}\label{eq:geometric-p}
 P(z)=\E[(-1)^{M_0}]\,\E[(-1)^{M_*-R}]
     =\eee^{-D(z)}\E[(-1)^{M_*-R}].
\end{equation}
Here we used~\eqref{eq:poisson-pgf} with \(t=-1\) and \(a=D(z)/2\).
In~\eqref{eq:randomized-cycle-q} the exponent \(d-R\) is already
determined by the nonzero cycle sums.

\medskip
\noindent
\emph{The event that the increments fail to linearly span \(\R^d\).}
We first estimate the error incurred by replacing the indicator
in~\eqref{eq:randomized-cycle-q} by \(1\). Since the support of the
increment distribution linearly spans \(\R^d\), it contains \(d\) linearly
independent vectors. We can choose open neighbourhoods of these
vectors so small that any choice of one vector from each neighbourhood
is linearly independent. Each neighbourhood has positive probability
under the increment distribution. By independence of the increments,
\(\alpha:=\PP[W_d=\R^d]>0\).

If \(W_n\ne\R^d\), none of the \(\lfloor n/d\rfloor\) consecutive
disjoint blocks of \(d\) increments linearly spans \(\R^d\). By independence
of the blocks, \(\PP[W_n\ne\R^d]\le(1-\alpha)^{\lfloor n/d\rfloor}\).
Conditioning on \(N\) and grouping the terms with the same value of
\(\lfloor n/d\rfloor\), we obtain
\begin{align*}
 \PP[W_N\ne\R^d]
 \le(1-z)\sum_{n=0}^\infty z^n(1-\alpha)^{\lfloor n/d\rfloor}
 =(1-z)\sum_{j=0}^\infty(1-\alpha)^j
      \sum_{i=0}^{d-1}z^{jd+i}
 \le\frac{d}{\alpha}(1-z).
\end{align*}
Since \(|(-1)^{d-R}|=1\), it follows from~\eqref{eq:randomized-cycle-q}
that
\[
 \big|Q(z)-\big(1-\E[(-1)^{d-R}]\big)\big|
 =\big|\E[(-1)^{d-R}\ind_{\{W_N\ne\R^d\}}]\big|
 \le\PP[W_N\ne\R^d].
\]
Combining the two bounds gives
\begin{equation}\label{eq:geometric-q}
 Q(z)=1-\E[(-1)^{d-R}]+O(1-z).
\end{equation}

\medskip
\noindent
\emph{Cancellation on the event \(\{R=d\}\).}
Put \(Y:=1-(-1)^{d-R}\). Then \(Y=0\) on \(\{R=d\}\), and
\eqref{eq:geometric-q} gives \(Q(z)=\E[Y]+O(1-z)\).
To obtain a similar expression for \(P(z)\), observe that on
\(\{R=d\}\) the random variable \((-1)^{M_*-R}\) in~\eqref{eq:geometric-p}
equals \((-1)^{M_*-d}\). We subtract the latter random variable
on the entire probability space, since its expectation can be
computed explicitly. Indeed, by~\eqref{eq:poisson-pgf}
and~\eqref{eq:poisson-means},
\[
 \eee^{-D(z)}\E[(-1)^{M_*-d}]
 =(-1)^d\eee^{-D(z)-2\lambda(z)}=(-1)^d(1-z).
\]
The difference factors as
\[
 (-1)^{M_*-R}-(-1)^{M_*-d}
 =(-1)^{M_*-R}\big(1-(-1)^{d-R}\big)=(-1)^{M_*-R}Y.
\]
We have thus obtained
\begin{align}
 P(z)&=(-1)^d(1-z)+\eee^{-D(z)}\E[(-1)^{M_*-R}Y],
 \label{eq:geometric-p-centered}\\
 Q(z)&=\E[Y]+O(1-z).\label{eq:geometric-q-centered}
\end{align}

\medskip
\noindent
\emph{Contribution of \(d-1\) linearly independent nonzero cycle sums.}
By~\eqref{eq:exceptional-rank}, the sample space is the disjoint
union of \(\{R=d\}\), \(\{M_*=R=d-1\}\) and \(\mathcal E_z\).
On the first event, \(Y=0\). On the second event,
\(Y=1-(-1)^1=2\) and \((-1)^{M_*-R}=1\). Consequently,
\begin{align*}
 \E[(-1)^{M_*-R}Y]
 &=2\PP[M_*=R=d-1]+\E[(-1)^{M_*-R}Y\ind_{\mathcal E_z}],\\
 \E[Y]&=2\PP[M_*=R=d-1]+\E[Y\ind_{\mathcal E_z}].
\end{align*}
Since \(|Y|\le2\), the last term in each line is bounded in absolute
value by \(2\Delta(z)\). Moreover, since \(R\le M_*\),
\[
 0\le\PP[M_*=d-1]-\PP[M_*=R=d-1]
 =\PP[M_*=d-1,\ R<d-1]\le\Delta(z).
\]
Thus both expectations on the left-hand sides equal
\(2\PP[M_*=d-1]+O(\Delta(z))\). Substituting into
\eqref{eq:geometric-p-centered} and~\eqref{eq:geometric-q-centered}
and using \(\eee^{-D(z)}\le1\) proves~\eqref{eq:geometric-p-reduction}
and~\eqref{eq:geometric-q-reduction}.
\end{proof}

We now make the formulas in Lemma~\ref{lem:geometric-reduction}
more explicit by evaluating the probability \(\PP[M_*=d-1]\).
Since \(M_*\) has a Poisson distribution with mean
\(\lambda(z)\), it follows from~\eqref{eq:poisson-means} that
\[
 \PP[M_*=d-1]
 =\eee^{-\lambda(z)}\frac{\lambda(z)^{d-1}}{(d-1)!}
 =\sqrt{1-z}\,\eee^{D(z)/2}\frac{\lambda(z)^{d-1}}{(d-1)!}.
\]
Substituting into~\eqref{eq:geometric-p-reduction}
and~\eqref{eq:geometric-q-reduction} of
Lemma~\ref{lem:geometric-reduction} gives, as \(z\uparrow1\),
\begin{align}
 P(z)&=\frac{2\eee^{-D(z)/2}}{(d-1)!}
       \sqrt{1-z}\,\lambda(z)^{d-1}
       +O\big(\Delta(z)+1-z\big),
       \label{eq:geometric-p-main}\\
 Q(z)&=\frac{2\eee^{D(z)/2}}{(d-1)!}
       \sqrt{1-z}\,\lambda(z)^{d-1}
       +O\big(\Delta(z)+1-z\big).
       \label{eq:geometric-q-main}
\end{align}

In view of~\eqref{eq:poisson-means-limits} and the fact that
\(1-z=o(\sqrt{1-z}\,\lambda(z)^{d-1})\), to establish the
desired asymptotics~\eqref{eq:geometric-p-asymptotics}
and~\eqref{eq:geometric-q-asymptotics}, it remains to show that
\[
 \Delta(z)=o\big(\PP[M_*=d-1]\big),\qquad z\uparrow1.
\]
In fact, in Subsection~\ref{subsec:linear-dependencies}
we shall prove the stronger estimate
\[
 \Delta(z)=O\big(\PP[M_*=d-2]\big),\qquad z\uparrow1.
\]
Indeed, since \(M_*\) has a Poisson distribution,
\[
 \frac{\PP[M_*=d-2]}{\PP[M_*=d-1]}
 =\frac{d-1}{\lambda(z)}\longrightarrow0
 \qquad\text{as }z\uparrow1.
\]

\subsection{Linear dependencies among the nonzero cycle sums}
\label{subsec:linear-dependencies}

Recall that \(M_*\) is the number of retained cycles \(C\) for which
\(S_C\ne0\), and that \(R\) is the dimension of the linear span of
these nonzero sums. For the probability
\(\Delta(z)=\PP[\mathcal E_z]\) of the event \(\mathcal E_z= \{R<d,\ (M_*,R)\ne(d-1,d-1)\}\) defined
in~\eqref{eq:exceptional-rank}, our aim is to show that
\(\Delta(z)=O(\PP[M_*=d-2])\) as \(z\uparrow1\).

Since \(R\le M_*\), we can split \(\mathcal E_z\) into two disjoint
cases. If \(R=M_*\), the definition of \(\mathcal E_z\) requires
\(R\le d-2\). If \(R<M_*\), at least one nonzero sum is present,
so \(1\le R\le d-1\). Thus
\begin{equation}\label{eq:delta-decomposition}
 \Delta(z)
 =\sum_{r=0}^{d-2}\PP[R=M_*=r]
  +\sum_{r=1}^{d-1}\PP[R=r,\ M_*>r].
\end{equation}
The first sum is at most \(\PP[M_*\le d-2]\). Recall
from~\eqref{eq:poisson-means} and~\eqref{eq:poisson-means-limits}
that \(M_*\) has a Poisson distribution with mean
\(\lambda(z)\to\infty\) as \(z\uparrow1\). Hence
\begin{equation}\label{eq:poisson-lower-tail}
 \frac{\PP[M_*\le d-2]}{\PP[M_*=d-2]}
 =\sum_{r=0}^{d-2}\frac{(d-2)!}{r!}\lambda(z)^{r-(d-2)}
 \longrightarrow 1.
\end{equation}

The second sum in~\eqref{eq:delta-decomposition} accounts for
the cases in which the nonzero cycle sums are linearly dependent
and fail to span \(\R^d\). We shall bound its \(r\)-th term by a
constant times \(\PP[M_*=r-1]\). To this end, we first estimate
the probability that \(S_k\) belongs to a proper linear subspace
of \(\R^d\). The estimate must be uniform in the subspace, since
we shall apply it to the span of a random family of cycle sums.

\begin{lemma}\label{lem:subspace-bound}
There is a constant \(c_1<\infty\) such that, for every \(k\ge1\)
and every proper linear subspace \(L\) of \(\R^d\),
\begin{equation}\label{eq:subspace-bound}
 \PP[S_k\in L]\le\frac{c_1}{\sqrt{k}}.
\end{equation}
\end{lemma}

\begin{proof}
Choose linearly independent points \(v_1,\ldots,v_d\) in the support
of the distribution of \(\xi_1\). No unit vector is orthogonal to
all of them. Hence, by continuity and compactness of the unit sphere,
\[
 2a:=\min_{\|u\|=1}\max_{1\le i\le d}|\langle u,v_i\rangle|>0.
\]
Since each \(v_i\) belongs to the support, we also have
\(p:=\min_{1\le i\le d}\PP[\|\xi_1-v_i\|<a]>0\).

Fix a unit vector \(u\). Choose \(i\in\{1,\ldots,d\}\) and
\(\varepsilon\in\{-1,1\}\) such that
\(\langle u,\varepsilon v_i\rangle\ge2a\). If
\(\|\xi_1-\varepsilon v_i\|<a\), then
\(\langle u,\xi_1\rangle\ge\langle u,\varepsilon v_i\rangle
-\|\xi_1-\varepsilon v_i\|>a\). By symmetry,
\[
 \PP[\langle u,\xi_1\rangle<-a]
 =\PP[\langle u,\xi_1\rangle>a]
 \ge\PP[\|\xi_1-\varepsilon v_i\|<a]
 =\PP[\|\xi_1-v_i\|<a]\ge p.
\]
Every interval of length \(a\) is disjoint from at least one of
the half-lines \((-\infty,-a)\) and \((a,\infty)\). Thus
\(Q_{\langle u,\xi_1\rangle}(a)\le1-p\) for every unit vector \(u\),
where \(Q_Y\) denotes the concentration function of a real-valued
random variable \(Y\) as defined in Appendix~\ref{sec:appendix}.

Given \(L\), choose a unit vector \(u\in L^\perp\). If \(S_k\in L\),
then \(\langle u,S_k\rangle=0\). Applying~\eqref{eq:kr-iid}
with \(X_i=\langle u,\xi_i\rangle\) and \(h=a\), we obtain
\[
 \PP[S_k\in L]\le\PP[\langle u,S_k\rangle=0]
 \le Q_{\langle u,S_k\rangle}(a)\le\frac{C}{\sqrt{kp}}.
\]
Since \(p\) is independent of \(u\), this proves~\eqref{eq:subspace-bound}
with \(c_1=C/\sqrt p\).
\end{proof}

\begin{lemma}\label{lem:dependent-sums}
For every \(r\in\{1,\ldots,d-1\}\), as \(z\uparrow1\),
\begin{equation}\label{eq:dependent-sums}
 \PP[R=r,\ M_*>r]=O\big(\PP[M_*=r-1]\big).
\end{equation}
\end{lemma}

\begin{proof}
\emph{The cycle lengths and the corresponding sums.}
For each nonzero retained cycle sum \(S_C\), we keep track of
the length \(|C|\) of its cycle. As shown in the proof of
Lemma~\ref{lem:poisson-cycle-sums}\ref{it:poisson-cycle-process},
the pairs \((|C|,S_C)\), \(C\in\mathcal C_+\), form a Poisson
point process. Restricting this process to the pairs with \(S_C\ne0\)
gives a Poisson point process of total intensity \(\lambda(z)\).
Its intensity measure assigns mass
\(z^k\PP[S_k\in B\setminus\{0\}]/(2k)\) to \(\{k\}\times B\).

For \(m\ge1\), denote conditional probability and expectation
given \(M_*=m\) by \(\PP_m\) and \(\E_m\), respectively.
List the \(m\) pairs in uniform random order as
\((T_1,X_1),\ldots,(T_m,X_m)\). Applying the argument in the proof
of Lemma~\ref{lem:poisson-cycle-sums}\ref{it:poisson-nonzero-law}
to the pairs, we see that under \(\PP_m\) they are i.i.d.\ with
\begin{equation}\label{eq:length-and-sum}
 \PP_m[T_i=k,\ X_i\in B]
 =\frac{z^k}{2k\lambda(z)}\PP[S_k\in B\setminus\{0\}],
 \qquad k\ge1,\quad B\subseteq\R^d\text{ Borel}.
\end{equation}
For every proper linear subspace \(L\) of \(\R^d\) and every
\(k\ge1\), it follows from~\eqref{eq:length-and-sum}
and~\eqref{eq:subspace-bound} that
\begin{equation}\label{eq:long-cycles-in-subspace}
 \begin{aligned}
 \PP_m[T_i\ge k,\ X_i\in L]
 =\frac{1}{2\lambda(z)}\sum_{\ell=k}^\infty
   \frac{z^\ell}{\ell}\PP[S_\ell\in L\setminus\{0\}]
 \le\frac{c_1}{2\lambda(z)}\sum_{\ell=k}^\infty\ell^{-3/2}
 \le\frac{c_2}{\lambda(z)\sqrt{k}},
 \end{aligned}
\end{equation}
where the last inequality follows by comparison with an integral.

\medskip
\noindent
\emph{Why choose a shortest cycle?}
Fix \(r\in\{1,\ldots,d-1\}\) and write \(m=r+j\) with \(j\ge1\).
To see how small \(\PP_m[R=r]\) should be, observe that
\[
 \frac{\PP[R=r,\ M_*=r+j]}{\PP[M_*=r-1]}
 =\frac{(r-1)!}{(r+j)!}\lambda(z)^{j+1}\PP_m[R=r].
\]
Thus we seek a bound on \(\PP_m[R=r]\) containing a factor
\(\lambda(z)^{-(j+1)}\). We shall also keep track of the dependence
on \(j\) in order to sum over \(j\ge1\).

On \(\{R=r\}\), some \(r\) of the vectors \(X_1,\ldots,X_m\)
form a basis of their span. For any fixed choice of \(r\) indices,
the probability that all \(j\) remaining vectors belong to the span
of the chosen vectors is at most \((c_2/\lambda(z))^j\). Indeed, we can
condition on the chosen pairs and apply~\eqref{eq:long-cycles-in-subspace}
with \(k=1\) to each remaining pair. This gives only \(j\) powers
of \(1/\lambda(z)\).

The key observation is that we can include in the basis the sum
corresponding to a shortest cycle among the \(m\) cycles. If this
cycle has length \(k\), then each of the \(j\) remaining cycles
has length at least \(k\). We can therefore use the factor
\(k^{-1/2}\) in~\eqref{eq:long-cycles-in-subspace} for each of
these cycles. We shall see that averaging \(k^{-j/2}\) over the
length at a fixed index supplies the additional factor \(1/\lambda(z)\).

\medskip
\noindent
\emph{Choice of a basis.}
For each \(r\)-element subset \(I\) of \(\{1,\ldots,m\}\) and
each \(i\in I\), put \(L_I:=\spanop\{X_a:a\in I\}\) and define
\[
 A_{i,I}:=\{T_b\ge T_i,\ X_b\in L_I
            \text{ for every }b\in\{1,\ldots,m\}\setminus I\}.
\]
On \(\{R=r\}\), choose any index \(i\) for which \(T_i\) is minimal.
Since \(X_i\ne0\), we can extend \(X_i\) to a basis of
\(\spanop\{X_1,\ldots,X_m\}\) by choosing \(r-1\) further vectors
from this family. Let \(I\) be the set of indices of the basis
vectors. Every \(X_b\) with \(b\notin I\) belongs to \(L_I\), and
\(T_b\ge T_i\) by the choice of \(i\). This proves the inclusion
\begin{equation}\label{eq:dependent-sums-cover}
 \{R=r\}\subseteq
 \bigcup_{\substack{I\subseteq\{1,\ldots,m\}\\ |I|=r}}
 \ \bigcup_{i\in I} A_{i,I}.
\end{equation}

\medskip
\noindent
\emph{Estimate for fixed \(I\) and \(i\).}
Fix \(I\) and \(i\in I\) before observing the pairs. We condition
only on the pairs \((T_a,X_a)\) with \(a\in I\). In particular,
we do not condition on \(T_i\) being minimal. Under this conditioning,
\(T_i\) and \(L_I\) are known, and the remaining \(j\) pairs are
independent with the distribution in~\eqref{eq:length-and-sum}.
Since \(\dim L_I\le r<d\), we may apply~\eqref{eq:long-cycles-in-subspace}
with \(L=L_I\) and \(k=T_i\). It follows that
\[
 \PP_m\big[A_{i,I}\mid (T_a,X_a),\ a\in I\big]
 \le\left(\frac{c_2}{\lambda(z)\sqrt{T_i}}\right)^j.
\]
Taking expectations gives
\(\PP_m[A_{i,I}]\le(c_2/\lambda(z))^j\E_m[T_i^{-j/2}]\).
Since \(j\ge1\) and \(T_i\ge1\), we obtain from~\eqref{eq:length-and-sum}
that
\[
 \E_m[T_i^{-j/2}]
 \le\E_m[T_i^{-1/2}]
 =\frac{1}{2\lambda(z)}\sum_{k=1}^\infty
   \frac{z^k\PP[S_k\ne0]}{k^{3/2}}
 \le\frac{c_3}{\lambda(z)},
 \qquad c_3:=\frac12\sum_{k=1}^\infty k^{-3/2}<\infty.
\]
Thus \(\PP_m[A_{i,I}]\le c_3c_2^j/\lambda(z)^{j+1}\).

\medskip
\noindent
\emph{Summation over the choices of \(I\) and \(i\) and over \(j\).}
There are \(\binom mr\) choices of \(I\) and \(r\) choices of
\(i\in I\). Applying the union bound in~\eqref{eq:dependent-sums-cover}
and recalling that \(m=r+j\), we obtain
\[
 \PP_m[R=r]\le r\binom mr\frac{c_3c_2^j}{\lambda(z)^{j+1}}
 =\frac{m!}{(r-1)!\,j!}\frac{c_3c_2^j}{\lambda(z)^{j+1}}.
\]
Multiplying by \(\PP[M_*=m]=\eee^{-\lambda(z)}\lambda(z)^m/m!\) gives
\[
 \PP[R=r,\ M_*=r+j]
 \le\frac{\eee^{-\lambda(z)}\lambda(z)^{r-1}}{(r-1)!}
     \frac{c_3c_2^j}{j!}
 =\PP[M_*=r-1]\frac{c_3c_2^j}{j!}.
\]
Summing over \(j\ge1\) yields
\(\PP[R=r,\ M_*>r]\le c_3(\eee^{c_2}-1)\PP[M_*=r-1]\),
which proves~\eqref{eq:dependent-sums}.
\end{proof}

\medskip
\noindent
\emph{Estimate of \(\Delta(z)\).}
Applying Lemma~\ref{lem:dependent-sums} to the second sum
in~\eqref{eq:delta-decomposition}, we obtain
\[
 \sum_{r=1}^{d-1}\PP[R=r,\ M_*>r]
 =O\left(\sum_{r=1}^{d-1}\PP[M_*=r-1]\right)
 =O\big(\PP[M_*\le d-2]\big).
\]
The first sum in~\eqref{eq:delta-decomposition} is bounded by the
same probability. Hence, by~\eqref{eq:poisson-lower-tail}, as \(z\uparrow1\),
\begin{equation}\label{eq:delta-bound}
 \Delta(z)=O\big(\PP[M_*=d-2]\big)
          =O\big(\sqrt{1-z}\,\lambda(z)^{d-2}\big),
\end{equation}
where the last equality follows from
\(\eee^{-\lambda(z)}=\sqrt{1-z}\,\eee^{D(z)/2}\) and \(D(z)\le D<\infty\).

Combining~\eqref{eq:delta-bound} with
\eqref{eq:geometric-p-main} and~\eqref{eq:geometric-q-main}
and recalling that \(D(z)\to D\) and
\(\lambda(z)\sim\frac12\log\frac1{1-z}\), we obtain
the desired asymptotics~\eqref{eq:geometric-p-asymptotics}
and~\eqref{eq:geometric-q-asymptotics}.

We thus see that linear dependencies among the nonzero cycle
sums contribute only to lower-order terms. Among the possible
failures of general position, only cycle sums equal to zero
affect the leading constants, through the factors
\(\eee^{-D/2}\) and \(\eee^{D/2}\), respectively.

\subsection{Completion of the proof of Theorem~\ref{thm:non-absorption}}
\label{subsec:completion}
It remains to pass from the asymptotics of the functions
\(P(z)\) and \(Q(z)\) as \(z\uparrow1\) to those of \(p_n\) and
\(q_n\) as \(n\to\infty\). For this purpose, we shall use the
Hardy--Littlewood--Karamata Tauberian theorem in the form
of~\eqref{eq:hlk-log-powers} stated in Appendix~\ref{sec:appendix}.

By~\eqref{eq:delta-bound} and~\eqref{eq:poisson-means-limits},
\(\Delta(z)+1-z=o\big(\sqrt{1-z}\,\lambda(z)^{d-1}\big)\) as \(z\uparrow1\).
Dividing~\eqref{eq:geometric-p-main} and~\eqref{eq:geometric-q-main}
by \(1-z\) and using~\eqref{eq:geometric-averages} together with
\(D(z)\to D\) and \(\lambda(z)\sim\frac12\log\frac1{1-z}\), we obtain,
as \(z\uparrow1\),
\begin{align}
 \sum_{n=0}^\infty p_nz^n
 &\sim\frac{\eee^{-D/2}}{2^{d-2}(d-1)!\sqrt{1-z}}
      \left(\log\frac1{1-z}\right)^{d-1},
 \label{eq:p-series-asymptotics}\\
 \sum_{n=0}^\infty q_nz^n
 &\sim\frac{\eee^{D/2}}{2^{d-2}(d-1)!\sqrt{1-z}}
      \left(\log\frac1{1-z}\right)^{d-1}.
 \label{eq:q-series-asymptotics}
\end{align}
For \(n\ge1\) we have \(H_n\subseteq H_{n+1}\) and
\(\Int H_n\subseteq\Int H_{n+1}\). Together with \(p_0=q_0=1\),
this shows that both \((p_n)_{n\ge0}\) and \((q_n)_{n\ge0}\)
are nonincreasing. Applying~\eqref{eq:hlk-log-powers} with \(m=d-1\)
to~\eqref{eq:p-series-asymptotics} and~\eqref{eq:q-series-asymptotics},
we obtain, as \(n\to\infty\),
\[
 p_n\sim\frac{\eee^{-D/2}(\log n)^{d-1}}{2^{d-2}(d-1)!\sqrt{\pi n}},
 \qquad
 q_n\sim\frac{\eee^{D/2}(\log n)^{d-1}}{2^{d-2}(d-1)!\sqrt{\pi n}}.
\]
Comparison with~\eqref{eq:kvz-asymptotics} proves
\eqref{eq:main-non-absorption} and~\eqref{eq:main-interior-non-absorption}.
Finally, \(p_n/q_n\to\eee^{-D}\), which gives~\eqref{eq:conditional-boundary}
since \(\PP[0\in\partial H_n]=q_n-p_n\).\qed

\appendix
\section{Two classical results from probability theory}\label{sec:appendix}

\subsection{Kolmogorov--Rogozin inequality}
For a real-valued random variable \(X\), its \emph{concentration function}
is defined by
\[
 Q_X(h):=\sup_{x\in\R}\PP[X\in[x,x+h]],\qquad h\ge0.
\]
In particular, \(Q_X(0)=\sup_{x\in\R}\PP[X=x]\).

\begin{theorem}[Kolmogorov--Rogozin inequality {\cite[Theorem~1]{Rogozin1961}}]
\label{thm:kolmogorov-rogozin}
Let \(X_1,\ldots,X_k\) be independent real-valued random variables
and put \(T_k:=X_1+\cdots+X_k\). For \(0<h\le H\), we have
\begin{equation}\label{eq:kolmogorov-rogozin}
 Q_{T_k}(H)\le
 \frac{CH}{h\sqrt{\sum_{i=1}^k(1-Q_{X_i}(h))}},
\end{equation}
provided that the denominator is positive. Here \(C\) is an
absolute constant.
\end{theorem}

Suppose that \(X_1,X_2,\ldots\) are i.i.d.\ and that
\(Q_{X_1}(h)\le1-p\) for some \(h>0\) and \(p>0\).
Taking \(H=h\) in~\eqref{eq:kolmogorov-rogozin} gives
\begin{equation}\label{eq:kr-iid}
 \sup_{x\in\R}\PP[T_k\in[x,x+h]]
 \le\frac{C}{\sqrt{kp}},\qquad k\ge1.
\end{equation}

Next we claim that if \(X_1,X_2,\ldots\) are i.i.d.\ real-valued
random variables with a nondegenerate distribution, then
\begin{equation}\label{eq:kr-atoms}
 \sup_{x\in\R}\PP[T_k=x]=O(k^{-1/2}),
 \qquad k\to\infty.
\end{equation}
To prove this claim, it suffices, in view of~\eqref{eq:kr-iid},
to find \(h>0\) and \(p>0\) such that \(Q_{X_1}(h)\le1-p\).
Since the distribution of \(X_1\) is nondegenerate, we can
choose \(a<b\) such that
\[
 p:=\min\{\PP[X_1\le a],\PP[X_1\ge b]\}>0.
\]
Fix any \(h\in(0,b-a)\). Every interval of length \(h\)
is disjoint from at least one of the half-lines
\((-\infty,a]\) and \([b,\infty)\), so that
\(Q_{X_1}(h)\le1-p\). Applying~\eqref{eq:kr-iid}, we obtain
\[
 \sup_{x\in\R}\PP[T_k=x]
 \le Q_{T_k}(h)\le\frac{C}{\sqrt{kp}},
\]
which proves~\eqref{eq:kr-atoms}.

\subsection{Hardy--Littlewood--Karamata Tauberian theorem}
A positive measurable function \(L\) defined on some interval
\((x_0,\infty)\) is \emph{slowly varying at infinity} if
\(L(tx)/L(x)\to1\) as \(x\to\infty\) for every fixed \(t>0\).
For the following result on power series, see Bingham, Goldie and
Teugels~\cite[Corollary~1.7.3, p.~40, in particular~(1.7.7)]{BGT1987}.

\begin{theorem}[Hardy--Littlewood--Karamata Tauberian theorem]
\label{thm:hardy-littlewood-karamata}
Let \(u_0,u_1,\ldots\) be nonnegative real numbers such that
\(U(z):=\sum_{n=0}^\infty u_nz^n\) converges for \(0\le z<1\).
Let \(C>0\), \(\rho>0\) and let \(L\) be slowly varying at infinity.
Then
\begin{equation}\label{eq:hlk-series}
 U(z)\sim\frac{C}{(1-z)^\rho}L\left(\frac1{1-z}\right),
 \qquad z\uparrow1,
\end{equation}
if and only if
\begin{equation}\label{eq:hlk-partial-sums}
 \sum_{j=0}^n u_j\sim\frac{C}{\Gamma(1+\rho)}n^\rho L(n),
 \qquad n\to\infty.
\end{equation}
If, in addition, \((u_n)_{n\ge0}\) is ultimately monotone, then
both~\eqref{eq:hlk-series} and~\eqref{eq:hlk-partial-sums}
are equivalent to
\begin{equation}\label{eq:hlk-coefficients}
 u_n\sim\frac{C}{\Gamma(\rho)}n^{\rho-1}L(n),\qquad n\to\infty.
\end{equation}
\end{theorem}

In both applications needed here the coefficients are nonincreasing and
\(\rho=1/2\). For every integer \(m\ge0\), the function
\(L(x)=(\log x)^m\), \(x>1\), is slowly varying at infinity since
\(\log(tx)/\log x\to1\) for every fixed \(t>0\).
Since \(\Gamma(1/2)=\sqrt{\pi}\), Theorem~\ref{thm:hardy-littlewood-karamata}
gives, for nonnegative nonincreasing coefficients,
\begin{equation}\label{eq:hlk-log-powers}
 U(z)\sim\frac{C}{\sqrt{1-z}}\left(\log\frac1{1-z}\right)^m
 \quad(z\uparrow1)
 \quad\Longrightarrow\quad
 u_n\sim\frac{C(\log n)^m}{\sqrt{\pi n}}\quad(n\to\infty).
\end{equation}
We use \(m=0\) for the two series in~\eqref{eq:sparre-andersen}
and \(m=d-1\) for those in~\eqref{eq:p-series-asymptotics}
and~\eqref{eq:q-series-asymptotics}.

\section*{Declarations}

\subsection*{Statement on the use of artificial intelligence}
This paper grew out of an extended dialogue between the human author
and ChatGPT (GPT-6.3 Astra). The main mathematical ideas in
the paper are due to ChatGPT, which proved the main results and
drafted the manuscript. The human author posed the research
questions, guided the investigation, and shaped the organization and exposition of the
paper. The human author understands the mathematical
arguments involved, and takes full responsibility for the
contents of the paper.

\subsection*{Acknowledgements}
This work was funded by the Deutsche Forschungsgemeinschaft
(DFG, German Research Foundation) under Germany's Excellence
Strategy -- EXC 2044/2 -- 390685587, Mathematics M\"unster:
\emph{Dynamics--Geometry--Structure}.
It was also supported by the Research Training Group
\emph{Rigorous Analysis of Complex Random Systems}, funded by
the Deutsche Forschungsgemeinschaft  -- GRK 3027 -- Project number 524444762.

\subsection*{Conflict of interest statement}
The author declares that he has no conflict of interest.

\subsection*{Data availability statement}
We do not analyze or generate any datasets.

\bibliographystyle{amsplain}
\bibliography{references}

\end{document}